\documentclass[preprint,sort&compress,12pt]{elsarticle}
\usepackage{amsmath,amssymb,amsthm}
\usepackage{xcolor}
\usepackage[thicklines]{cancel}
\usepackage{hyperref}
\hypersetup{hidelinks,pdftitle={Stability of Monotonically Non-increasing Density Profiles},
pdfsubject={H1 density; flat background regions; proof-status annotations}}

\allowdisplaybreaks

\DeclareMathOperator{\diver}{div}
\DeclareMathOperator{\curl}{curl}
\numberwithin{equation}{section}
\begin{document}
\begin{frontmatter}
\title{Stability of Monotonically Non-increasing Density Profiles \\
of Gravity-driven Non-homogeneous Viscous Fluids}
\author[FJ]{Fei Jiang}
\ead{jiangfei0591@163.com} 
\author[FJ]{Xiaole Zheng\corref{cor1}}
\ead{zhengxiaole96@163.com} 
\cortext[cor1]{Corresponding author.}
\address[FJ]{School of Mathematics and Statistics, Fuzhou University, Fuzhou, 350108, China.} 
\begin{abstract}
Considering a rest-state solution $(\bar{\rho}(x_3),\mathbf{0})$ for the three-dimensional {nonlinear} equations of a gravity-driven non-homogeneous incompressible viscous fluid in a domain $\Omega$ with a no-slip boundary condition of velocity, it is well known that if
the density profile $\bar{\rho}(x_3)$ is monotonically non-increasing in the direction opposite to gravity (i.e. $\bar{\rho}'(x_3)\leqslant 0$ in $\Omega$, which is called the \emph{stability condition} of the rest-state solution), the {linearized} equations around the rest-state solution are stable; else the linearized equations are unstable, since Chandrasekhar's pioneering work (Proc. Cambridge Philos. Soc. 51: 162--178, 1955). Later Jiang--Jiang constructed unstable solutions for the  {nonlinear} equations when the stability condition fails (Adv. Math. 264: 831--863, 2014). However, to the best of our knowledge, it is still not clear whether the \emph{nonlinear} equations
are stable for the small perturbation solutions under the \emph{stability condition}. In this paper, we provide a positive answer for $\Omega$ being a bounded domain or a slab. The key idea for closing the stability energy estimate in our result is to substitute the time-derivative of a new modified potential energy density, motivated by Holliday--McIntyre's result (J. Fluid Mech. 107:221--225, 1981), for the gravitational work per unit time in the kinetic energy identity.
\end{abstract}

\end{frontmatter}

\renewcommand{\rmdefault}{lmr}
\renewcommand{\sfdefault}{lmss}
\renewcommand{\ttdefault}{lmtt} 
\newtheorem{theorem}{Theorem}[section]
\newtheorem{conclusion}{Conclusion}[section]
\newtheorem{proposition}{Proposition}[section]
\newtheorem{lemma}{Lemma}[section]
\newdefinition{remark}{Remark}[section]
\newcommand{\bu}{u}
\newcommand{\e}{\mathbf e^3}
\newcommand{\dd}{\,\mathrm dx}
\newcommand{\dt}{\,\mathrm dt}
\section{Introduction}\label{261211}

 The motion of a nonhomogeneous incompressible viscous fluid driven by gravity in a domain $\Omega$ is governed by the three-dimensional (abbr.3D) incompressible Navier--Stokes equations \cite{L96}:
\begin{equation}\label{fs}
	\begin{cases}
		\rho_t+v\cdot\nabla\rho=0,\\
		\rho(v_t+v\cdot\nabla v)-\nu \Delta v+\nabla p=-g\rho\e,\\
		\diver v=0,
	\end{cases}
\end{equation}
where $\rho=\rho(x,t)$, $v=v(x,t)$ and $p=p(x,t)$ denote the density, velocity and pressure of the fluid, resp. The positive constants $\nu$ and $g$ represent the  shear viscosity coefficient and gravity constant. In addition $\e=(0,0,1)^\top$ is the vertical unit vector. We shall supplement \eqref{fs} with the initial and no-slip boundary conditions
\begin{equation*}
	(\rho,v)|_{t=0}=(\rho^0,v^0)\text{ in }\Omega\mbox{ and } 
	v|_{\partial \Omega}=0\text{ for }t>0.
\end{equation*}

Let $(\bar{\rho},\mathbf{0})$ be the rest-state solution of \eqref{fs} and let the corresponding equilibrium pressure be denoted by $\bar{p}$, where 
\begin{align}
\label{2612111155}
0<\bar{\rho}<\infty\mbox{ in }\overline{\Omega}
\end{align} and $\overline{\Omega}$ represents the closure of $\Omega$. Obviously, $\bar{p}$ is uniquely defined (up to a constant) by the hydrostatic equilibrium relation
\begin{equation}
\label{2612100916}
\nabla \bar{p}=-g\bar{\rho}\e \text{ in }\Omega.
\end{equation} 
Moreover it is easy to see from the above relation that $\bar{\rho}$ and $\bar{p}$ are independent of the spatial variables $x_1$ and $x_2$. Thus we can rewrite \eqref{2612100916} as follows: 
\begin{align*}
\bar{p}'(x_3)= -g\bar{\rho}(x_3).
\end{align*}
In this paper we are interested in the dynamic stability of the rest-state solution $(\bar{\rho},\mathbf{0})$.
\emph{Without loss of generality, in what follows we will take $\nu=g=1$} for simplicity, because the values of $\nu$ and $g$ do not have any impact on our dynamic stability result.

Introducing the perturbations
\begin{equation*}
	\varrho:=\rho-\bar{\rho},\  u=v-0\mbox{ and } P:=p-\bar{p}
\end{equation*}
and then setting $(\varrho^0,u^0)=(\rho^0-\bar{\rho},v^0)$,
we can rewrite \eqref{fs} as the following perturbation equations
\begin{equation}\label{s}
	\begin{cases}
		\varrho_t+\bar{\rho}'u_3+u\cdot\nabla\varrho=0,\\
		(\varrho+\bar{\rho})(u_t+u\cdot\nabla u)-\Delta u+\nabla P=-\varrho\e,\\
		\diver u=0,
	\end{cases} 
\end{equation}
and the corresponding initial and boundary conditions are
\begin{equation}\label{ibc}
	(\varrho,u)|_{t=0}=(\varrho^0,u^0)\mbox{ and } 
	u|_{\partial \Omega}=0.
\end{equation}
Thus the stability of the equilibrium solution $(\bar{\rho},\mathbf{0})$ reduces to the one of the zero solution of \eqref{s}.
We mention that omitting the nonlinear terms in \eqref{s} yields the linear equations
\begin{equation}\label{s1}
	\begin{cases}
		\varrho_t+ \bar{\rho}'u_3=0,\\
		 \bar{\rho}u_t-\Delta u+\nabla P=-\varrho\e,\\
		\diver u=0.
	\end{cases} 
\end{equation}

If the smooth density profile satisfies the stability condition
\begin{align}
\label{20261211}
\bar{\rho}'\leqslant 0, \mbox{ i.e. }\bar{\rho} \mbox{ is monotonically non-increasing},
\end{align} it is well known that the zero solution of the linear system \eqref{s1} is stable; else the zero solution is unstable \cite{C55}. Later Jiang--Jiang constructed unstable solutions for the perturbation equations \eqref{s} in a bounded domain, when the above stability condition fails,
i.e. 
$$\mbox{there exists a point }x^0\in \Omega \mbox{ such that }\bar{\rho}'(x_{3}^0)>0,$$
 where $x_3^0$ denotes the third component of $x^0$ \cite{JJ14}. 
 The above instability condition results in the occurrence of Rayleigh--Taylor instability in fluids \cite{D02,R83}; interested readers may also refer to \cite{JJJ26,JJZ20,PS10b} for the case of stratified fluids with an internal free boundary. \emph{However, to the best of our knowledge, it is still not clear whether the  equations \eqref{s}
are stable for the small (perturbation) solutions under the {stability condition} \eqref{20261211}}. In this paper, we provide a positive answer. Next we briefly introduce relevant stability results 
from existing literature and our new results in this paper. 

Let us first recall the kinetic energy identity of the perturbation problem of \eqref{s} and \eqref{ibc}:
\begin{align}
\label{2612111242}
	\frac12\frac{\mathrm d}{\mathrm dt}\int_\Omega\rho|u|^2\dd
	+\|\nabla u\|_{L^2(\Omega)}^2
	=-\int_\Omega\varrho u_3\dd,
\end{align}
which can be obtained by taking the inner product of \eqref{s}$_2$ with $u$ in $L^2(\Omega)$, and then using the integration by parts and the no-slip boundary condition in \eqref{ibc}.  The term on the right-hand side of the above identity represents the gravitational work per unit time.
To derive the estimate of $\varrho$, a natural approach is to first consider the case $\bar{\rho}'<0$ and then take the inner product of the mass equation \eqref{s}$_1$ with $\varrho/(-\bar{\rho}')$ in $L^2(\Omega)$. Combining the resulting identity with \eqref{2612111242} gives
\begin{align*}
	\frac12\frac{\mathrm d}{\mathrm dt}
	\int_\Omega\left(\rho|u|^2-\frac{\varrho^2}{\bar{\rho}'}\right)\dd
	+\|\nabla u\|_0^2
	=\frac12\int_\Omega
	\frac{\bar{\rho}''}{(\bar{\rho}')^2}\varrho^2u_3\dd=:\mathcal{N}.
\end{align*}
Due to the difficulty of estimating the nonlinear integral term $\mathcal{N}$ on the right-hand side of the above identity, 
Jiang--Jiang proposed an additional condition, i.e.
 \begin{align*}
\bar{\rho}'\mbox{ is a negative constant \cite{JJ14}}
\end{align*}
to delete the nonlinear integral term, and thus easily obtain the nonlinear stability result of small strong solutions in a general bounded domain. We mention that similar results can be also found in \cite{LTW25,JW26,FP04} for the nonhomogeneous incompressible viscous fluids in the other special domain settings. 
 
Recently, Dong--Li--Sun \cite{DLS26} considered the slab domain, i.e. $\Omega_0=\mathbb{R}^2\times (0,1)$, 
 and assumed that the initial data satisfy higher regularity conditions and boundary conditions, which include  
 \begin{align}\label{261211141}
\begin{cases}
\varrho^0=\partial_3\varrho^0=0
	\mbox{ on }\partial\Omega_0, \\
\Delta u^0-\nabla P|_{t=0}\in H_0^1(\Omega_0),\ 
	\left.(\Delta u_t-\nabla P_t)\right|_{t=0}
	\in H_0^1(\Omega_0).
\end{cases}
\end{align}
Under the above settings, they can derive the decay-in-time of $(\varrho,u)$ for controlling $\mathcal{N}$, and thus establish the nonlinear stability under the strict stability condition 
\begin{align}
\label{2026sdf1211}
\bar{\rho}'<0 \mbox{ in }\overline{\Omega}_0.
\end{align}

Motivated by the potential energy density introduced by Holliday--McIntyre for the case
\eqref{2026sdf1211} in \cite{HM81}, we construct a new modified potential energy density $W_\eta(\rho,x_3)$ for the case \eqref{20261211} to rewrite the kinetic energy identity \eqref{2612111242} as follows
\begin{align*}
	\frac{\mathrm{d}}{\mathrm{d}t}E(t)+\|\nabla u(t)\|_{L^2(\Omega)}^2=0,
\end{align*}
where the definition of $W_\eta(\rho,x_3)$ can be found in \eqref{26121114} and
\begin{equation}\label{e}
E(t):=\int_\Omega\left(\frac12\rho|u|^2+W_\eta(\rho,x_3)\right)\dd.
\end{equation}
The above new idea provides an important standing-point to further establish the stability result for the small solutions of \eqref{s} in a general bounded domain
under the {stability condition} \eqref{20261211}, see Theorem \ref{t} for the details. In particular, our result does not need the higher regularity conditions and boundary conditions as in \eqref{261211141}. In addition, a similar stability result can be obtained for the slab domain, see Theorem \ref{l1} for details.
Summarizing our stability result in Theorem \ref{t} and the nonlinear instability result in \cite{JJ14,J16}, we arrive at the following conclusion.
\begin{conclusion}
 {If the smooth density profile $\bar{\rho}$ defined on a bounded domain $\overline{\Omega}$ satisfies the stability condition 
\eqref{20261211}, the zero solution to the initial-boundary value problem \eqref{s}--\eqref{ibc} is stable in  $L^2(\Omega)\times W^{2,2}(\Omega)$ for the small solutions $(\varrho,u)$; else the zero solution is unstable.}
\end{conclusion}
 
The rest of this paper is organized as follows. We will present the notations and main results, i.e. Theorems \ref{t}--\ref{dg1}, in Section \ref{2612101026}, and then provide the corresponding proofs for Theorems \ref{t}--\ref{dg1} in Sections~\ref{p}--\ref{dg2}, resp.

\section{Main results}\label{2612101026}
Before stating our main results, we shall introduce the notations used throughout this paper.
For simplicity, we define
\begin{align*}
&L^s:=L^s(\Omega),\  W^{k,s}:=W^{k,s}(\Omega),\ H^k:=W^{k,2}(\Omega),\ 
H_0^1:=H_0^1(\Omega)\\
&H^1_\sigma:=H_0^1\cap \{\mathrm{div}u=0\},\  H^{-1}:=(H_0^1)^*,\ \|\cdot\|_k:=\|\cdot\|_{H^k},\\
&L^2_\sigma=\mbox{the closure of }
\bigl\{\boldsymbol\phi\in C_0^\infty(\Omega;\mathbb R^3)~|~
\diver\boldsymbol\phi=0\bigr\}\mbox{ in }  
L^2(\Omega;\mathbb R^3),
\end{align*}
where $k\geqslant 0$ and $s\geqslant 1$. It should be noted that $L^2=H^0$. We use the same notation for scalar and vector spaces, for example, the notation  $u\in X^3$ is simplified by $u\in X$ without causing confusion, where $X$ represents some Banach space. $\|(f^1,\ldots,f^n)\|_{X}:=\sqrt{\sum_{1\leqslant i\leqslant n}\|f^i\|_{X}^2}$, where $f^i$ may be a scalar function, or a vector function for $1\leqslant  i\leqslant  n$. $\mathbb P$ denotes the orthogonal projection from $L^2(\Omega;\mathbb R^3)$ onto $L^2_\sigma$. We define that 
\begin{align}
\label{26121218}
a:=\inf_{x\in {\Omega}}\{\bar{\rho}(x_3)\}/2\mbox{ and }b:=2\sup_{x\in {\Omega}}\{\bar{\rho}(x_3)\}.
\end{align}
Unless otherwise specified, $c$ is a generic positive constant at most depending on $a$, $b$, $\bar{\rho}$, 
the regularity parameter $\alpha$ of $\varrho^0$ and  $\Omega$, and may change from line to line. If the constants $c$ further depend on $T$, we denote them by $c(T)$. 
It should be noted that we consider two cases for the fluid domain: $\Omega$ is either a bounded $C^2$ domain or a slab, i.e. $$\Omega=\Omega_h:=\mathbb{R}^2\times (h_-,h_+).$$ However, from the context, the readers can determine which domain the constant $c$ depends on.  

\subsection{A bounded domain case}

We now state the first result, which concerns global(-in-time) well-posedness and large-time behavior of solutions for the initial-boundary value problem \eqref{s}--\eqref{ibc} in a general bounded domain $\Omega$.
\begin{theorem}\label{t}
Assume that $3<\alpha<\infty $, $\Omega$ is a $C^2$-bounded domain and the density profile $\bar{\rho}(x_3)\in C^2(\overline{\Omega})$  satisfies \eqref{2612111155} and \eqref{20261211}. Let  
$(\varrho^0,u^0)$ belong to $W^{1,\alpha}\times (H^2\cap H_\sigma^1)$ and 
$$a\leqslant  \inf_{x\in \Omega}\{\varrho^0 (x)+\bar{\rho}(x_3)\}\leqslant  \sup_{x\in \Omega}\{\varrho^0 (x)+\bar{\rho}(x_3)\}\leqslant b.$$
 There exists a sufficiently small constant $\varepsilon>0$, depending only on  $a$, $b$, $\bar{\rho}$ and $\Omega$ such that, 
for $(\varrho^0,u^0)$ further satisfying  
$$\|\varrho^0\|_0+\|u^0\|_2\leqslant\varepsilon  ,$$ 
 the initial-boundary value problem \eqref{s}--\eqref{ibc} admits a unique global strong solution $(\varrho,u)$ enjoying
\begin{enumerate}
  \item[(1)] the boundedness 
  \begin{align}
&\inf_{x\in \Omega}\{\varrho^0+\bar{\rho}(x_3)\} \leqslant \varrho+\bar{\rho}\leqslant  \sup_{x\in \Omega}\{\varrho^0+\bar{\rho}(x_3)\}, \label{2612081s8}
\end{align}
 and the regularity
\begin{align}\label{tc}
\begin{cases}
	\varrho\in C(\mathbb R^+_0;W^{1,\alpha}),\ 			u\in C(\mathbb R^+_0;H^2)\cap L^2(\mathbb R^+;W^{2,6}),\\
			u_t\in C(\mathbb R^+_0;L^2_\sigma)\cap L^2(\mathbb R^+;H_\sigma^1). 
\end{cases}	\end{align}
  \item[(2)] the stability estimate: for any $t\in \mathbb{R}^+$, 
	\begin{equation}\label{gb}
		\begin{split}
			&\|(\varrho,u_t,\nabla P)(t)\|_0^2+\|u(t)\|_2^2  +\int_0^t 
		 \|(u,u_t)\|_1^2\mathrm{d}\tau
			\lesssim  \|\varrho^0\|_0+\|u^0\|_2^2 .
		\end{split}
	\end{equation}
  \item[(3)] the asymptotic stability, i.e. letting $t \to \infty$, then
	\begin{align}
\label{vd}		&\|u(t)\|_1\to 0, \\
\label{ad}
& \|u_t(t)\|_0\to 0 ,\\
&\|\mathbb P(\varrho(t)\e-\Delta u(t))\|_0\to0. \label{26121022}
	\end{align}
  \item[(4)] the stability of time sequences of $\varrho$, i.e.  for any time sequence $\{t_n\}_{n=1}^{+\infty}\subset \mathbb{R}^+$ satisfying $t_n\to \infty $ as $n\to \infty$, there exists $\varrho_\infty$ such that, up to a subsequence (relabelled by $t_n$),
	\begin{align}
		&\varrho(t_n)\rightharpoonup\varrho_\infty\ \text{in }L^2\mbox{ as }n\to +\infty,\label{hs} 
\end{align}	
where $\varrho_\infty$ satisfies
\begin{align}
&(\partial_2\varrho_\infty,-\partial_1\varrho_\infty,0)=\mathbf{0}\text{ in }H^{-1}\mbox{ and }\int_\Omega\varrho_\infty\dd=\int_\Omega\varrho^0\dd.
		\label{hm}
	\end{align}
 In addition, there exists $P_\infty$ such that 
\begin{align}\nabla P_\infty=-\varrho_\infty\e\ \text{in }L^2. \label{hl1}
\end{align}
\end{enumerate}	
\end{theorem}
\begin{remark}
It should be noted that we can not expect $\varrho_\infty=0$. Indeed, let
$$\varrho=\delta \left(x_3-|\Omega|^{-1}\int_\Omega x_3\dd\right)\mbox{ and }u=\mathbf{0} ,$$
where the positive constant $\delta$ is so small that $\inf_{x\in \Omega}\{\bar{\rho}+\varrho\}>0 $, then $(\varrho,u)$
is a solution of the initial-boundary value problem \eqref{s}--\eqref{ibc} with the initial data
$(\varrho^0,u^0):=(\varrho,\mathbf{0})$. However, 
$\varrho$ is independent of $t$, and thus the weak-limit of $\varrho$ with respect to $t\to \infty$ is not zero.
\end{remark}

Thanks to the local(-in-time) well-posedness result of strong solutions to the initial-boundary value problem \eqref{s}--\eqref{ibc} in Proposition~\ref{le},  the global well-posedness reduces to deriving the key stability estimate \eqref{gb}. Next we briefly sketch how to obtain \eqref{gb}.

In Section \ref{261211}, we have mentioned that the solution satisfies the kinetic energy identity \eqref{2612111242}.
Since the energy identity provides no dissipation for $\varrho$, we can not directly control the term of the gravitational work on the right-hand side of the energy identity. To overcome this difficulty, we introduce the auxiliary profile 
\begin{align*}
\bar{\rho}_{\eta}(x_3):=\bar{\rho}(x_3)-\eta x_3
\end{align*}
 for sufficiently small $\eta>0$ satisfying $\bar{\rho}_{\eta}'=\bar{\rho}'-\eta<0$. As shown in Lemma~\ref{pd2}, the invertibility of $\bar{\rho}_{\eta}$ allows us to construct a potential energy density $W_\eta$ satisfying
\begin{align*}
\frac{\mathrm d}{\mathrm dt}\int_\Omega W_\eta(\rho,x_3)\dd=	\int_\Omega\varrho u_3\dd.
\end{align*}
Thus adding the above identity to the energy identity shows that the energy $E(t)$ defined by \eqref{e}
 satisfies
\begin{align}
	E(t)+\int_0^t\|\nabla u(\tau)\|_0^2\,\mathrm d\tau=E(0).
\label{12345564}
\end{align}

Exploiting the properties of $W_\eta$ and then taking
	\begin{align}\label{ac}
		\eta:=\|\varrho^0\|_0+\|u^0\|_2^2,
	\end{align}
we deduce from \eqref{12345564} that 
$$ \|(\varrho,u)\|_0^2+\int_0^t\|\nabla u(\tau)\|_0^2\,\mathrm d\tau\lesssim  \|\varrho^0\|_0+\|u^0\|_2^2 .$$
By the above lower-order estimate, together with standard higher-order estimates, we can further obtain the 
uniform-in-time estimate \eqref{gb} for small local solutions. Exploiting the previous uniform-in-time estimate  and the other higher-order estimates, which may increase in time,  we can extend the unique local solutions to the unique global solutions stated in Theorem \ref{t} by a standard continuity method, see Section \ref{26121222245} for the details.  

Finally the asymptotic stability and the stability of time sequences stated in Theorem \ref{t} can be easily obtained by a standard compactness argument, see Sections \ref{2612122248} and \ref{dddddd} for the details.

\subsection{A slab domain case}
Next we further extend Theorem \ref{t} involving a general bounded domain to the slab domain. 
\begin{theorem}\label{l1}
Assume that  $3<\alpha<\infty $, $\Omega=\Omega_h$ and the density profile $\bar{\rho}(x_3)\in C^2(\overline{\Omega})$  satisfies \eqref{2612111155}. Let  
$(\varrho^0,u^0)$ belong to $W^{1,\alpha}\times (H^2\cap H_\sigma^1)$ and 
$$a\leqslant \inf_{x\in \Omega}\{\varrho^0 (x)+\bar{\rho}(x_3)\}\leqslant \sup_{x\in \Omega}\{\varrho^0 (x)+\bar{\rho}(x_3)\}\leqslant b.$$
 There exists a constant $\varepsilon>0$, depending only on $a$, $b$,  $\bar{\rho}$ and  $\Omega$ such that, 
for $(\varrho^0,u^0)$ further either satisfying  
\begin{align}	&\bar{\rho}'<0\ \text{on }[h_-,h_+],\ \varrho^0\in L^2,\ 
	\|\varrho^0\|_0+\|u^0\|_2\leqslant\varepsilon,
	\label{lsd}
\end{align}
	or
\begin{align}\bar{\rho}'\leqslant 0\ \text{on }[h_-,h_+],\ \varrho^0\in L^1,\
	\|\varrho^0\|_{L^1}+\|u^0\|_2\leqslant\varepsilon,
	\label{lfd}
\end{align}
	then the initial-boundary value problem \eqref{s}--\eqref{ibc} admits a unique global strong solution $(\varrho,u)$ satisfying \eqref{2612081s8} and
\eqref{tc} 
with $\Omega=\Omega_h$ and
	\begin{align}
		&\sup_{t\in\mathbb R^+}
		\{\|(\varrho,u_t,\nabla P)(t)\|_0^2+\|u(t)\|_2^2\}
		+\int_0^\infty
	 \| (u, u_t)\|_1^2\dt\notag\\
		&\lesssim 
		\begin{cases}
			\|\varrho^0\|_0^2+\|u^0\|_2^2, & \text{if \eqref{lsd} is satisfied};\\
			\|\varrho^0\|_{L^1}+\|u^0\|_2^2, & \text{if \eqref{lfd}  is satisfied}.
		\end{cases}
		\label{lg}
	\end{align}
In addition, 
	\begin{align}
		\|u(t)\|_1+\|u_t(t)\|_0\to0\mbox{ and }
		\varrho(t)\rightharpoonup0\ \text{in }L^2\mbox{ as }t\to\infty .
		\label{ld}
	\end{align}
\end{theorem} 

 Because of the unboundedness of the domain $\Omega=\Omega_{h}$,  $\eta x_3\notin L^2$. 
 Therefore the integral of $W_\eta$ over $\Omega$ is infinite, and thus $W_\eta$ can not be directly applied to the proof of Theorem \ref{l1}. 
Motivated by the integral representation of $W_\eta$ in Remark~\ref{wp1}, we construct the potential energy directly from $\bar{\rho}$. To cover the case $\rho\notin[\bar{\rho}(h_+),\bar{\rho}(h_-)]$, we extend $\bar{\rho}$ to a continuous non-increasing function  $\widetilde{\rho}$ whose range contains $[a,b]$, see \eqref{r2} for the definition of  $\widetilde{\rho}$. Since $\bar{\rho}'\leqslant0$ does not guarantee that $\widetilde{\rho}^{-1}$ is well defined, we introduce
\begin{align*}
	\zeta(s):=\min\{y\in\mathbb R~|~\widetilde{\rho}(y)=s\}\mbox{ for } s\in[a,b],
\end{align*}
and then define the potential energy density by
\begin{align*}
	W(\rho,x_3):=\int_{\bar{\rho}(x_3)}^\rho
	\bigl(x_3-\zeta(s)\bigr)\,\mathrm ds,
\end{align*}
which also satisfies
\begin{align*}
	\frac{\mathrm d}{\mathrm dt}\int_{{\Omega}}W(\rho,x_3)\dd
	=\int_{{\Omega}}\varrho u_3\dd.
\end{align*}
With the above $W$ in hand, we can follow the arguments of Theorem \ref{t} to establish Theorem \ref{l1}.
However, for a general density profile $\bar{\rho}$ satisfying $\bar{\rho}'\leqslant0$, we have  $W(\rho,x_3)\lesssim |\varrho|$, and thus
\begin{align*}
	\int_{{\Omega}}W(\rho^0,x_3)\dd
	\lesssim \|\varrho^0\|_{L^1},
\end{align*}
which forces us to impose the additional $L^1$ smallness condition in \eqref{lfd}. 

\subsection{Growth of the $L^\alpha$-norm of spatial derivatives of $\varrho$}
We can not expect that the solutions $\varrho$ in Theorems~\ref{t} and \ref{l1} have a uniform-in-time estimate of norm $\|\cdot \|_{W^{1,\alpha}}$. Indeed, as the following theorem shows, the gravity may drive the $\|\cdot \|_{W^{1,\alpha}}$-norm of $\varrho$ to tend to infinity as $t\to\infty$ under the non-zero boundary condition of $\varrho^0$.

\begin{theorem}\label{dg1}
(1) If the initial data of $\varrho$ in Theorem~\ref{t} additionally satisfy
\begin{align}
\int_{\partial\Omega}\varrho^0 n_i\,\mathrm dS\ne0
\text{ for some }i\in\{1,2\},
\label{20261454}
\end{align}
where $n_i$ denotes the $i$th component of the outward unit normal on $\partial\Omega$ and 
$\Omega$ is a $C^2$-bounded domain, then
\begin{align}
\|\partial_i\varrho(t)\|_{L^\alpha(\Omega)}\to \infty
\text{ as }t\to\infty.
\label{bgg}\end{align} 

(2)	If the initial data of $\varrho$ in Theorem~\ref{l1} additionally satisfy \begin{align}\varrho^0|_{\partial\Omega}\not\equiv0, 
\label{1bgg}\end{align} 
where $\Omega=\Omega_h$, then
\begin{align}
\|\partial_3\varrho(t)\|_{{L^\alpha(\Omega_h)}}\to\infty
\text{ as }t\to\infty.
\label{lgg}
	\end{align} 
\end{theorem}

Since $(\varrho,u)$ in Theorem \ref{t} or \ref{l1} satisfies \eqref{s}$_1$ and the no-slip boundary condition of $u$, $\varrho$ enjoys the same boundary condition as the initial data $\varrho^0$. Thus we can use this fact to prove Theorem \ref{dg1} by contradiction. Indeed, if \eqref{bgg} resp. \eqref{lgg} fails, then we obtain a zero value condition, which contradicts the non-zero value conditions in \eqref{20261454} resp. \eqref{1bgg}. The detailed proofs will be provided in Section \ref{dg2}. 

\subsection{Extensions}
Finally we mention the Boussinesq (approximation) equations without thermal conductivity. 
The 3D Boussinesq equations read as follows:
\begin{equation}\label{0101ooo}\begin{cases}
 v_t+   v\cdot \nabla v+\nabla p/  \rho  
  =g (\alpha(\Theta-{\Theta}_{\mathrm{b}})-1)\e
  + \mu\Delta v , \\ 
  \Theta_t +v\cdot\nabla \Theta =\kappa \Delta \Theta , \\[1mm]
\mathrm{div}v =0 . \end{cases} \end{equation} 
We shall explain the physical meaning for the new notations appearing in the above equations.
The unknown  $\Theta=\Theta(x,t)$ represents the temperature. The parameters $ \rho$ and $\alpha$ denote the density constant at some properly chosen temperature parameter $\Theta_{\mathrm{b}}$, and the coefficient of volume expansion, resp.  $\kappa=k/(\rho c_{\mathrm{v}})$ and $\mu=\nu/\rho$ are the coefficient of thermometric conductivity and the kinematic viscosity, resp., where $c_{\mathrm{v}}$ is the specific heat at constant volume, $k$
the coefficient of heat conductivity and $\nu$ the shear viscosity coefficient. In addition, $g \rho\alpha(\Theta-{\Theta}_{\mathrm{b}})\e$ is the buoyancy (caused by expanding with heat and contracting with cold).

The rest-state solution of the above Boussinesq equations can be given by $(\mathbf{0},\bar{\Theta})$ with an associated equilibrium pressure $\bar{p}$, where   the temperature profile $\bar{\Theta}$ and $\bar{p}$  depend on $x_3$ only, and satisfy 
\begin{align*} \nabla \bar{p} =g \rho (\alpha(\bar{\Theta}-\Theta_{\mathrm{b}})-1)\e\mbox{ and } \Delta \bar{\Theta} =0.   
 \end{align*}

Denoting the perturbation to the rest-state solution by
$${u}= {v}- {0},\ \theta=\bar{\Theta}-\Theta,\   \beta=(p-\bar{p})/\rho ,$$
and then taking $g\alpha=\mu=1$ and $\kappa=0$ (i.e. zero thermal conductivity),  we deduce from \eqref{0101ooo} that   
\begin{equation}\label{0101oooxxxxx}\begin{cases}
  \theta_t -\bar{\Theta}'u_3+  u\cdot\nabla \theta=0,\\
  u_t+   u\cdot \nabla u +\nabla \beta- \Delta u  = - \theta \e  , \\
  \mathrm{div}u=0 .\end{cases}
\end{equation}
In particular, taking the following temperature profile 
\begin{align*}
\bar{\Theta}= \Theta_{\mathrm{b}}+  x_3,
\end{align*}  the equations in \eqref{0101oooxxxxx} reduce to 
\begin{equation}\label{0101oo}\begin{cases}
  \theta_t - u_3+  u\cdot\nabla \theta=0,\\
  u_t+   u\cdot \nabla u +\nabla \beta- \Delta u  = - \theta \e  , \\
  \mathrm{div}u=0 .\end{cases}
\end{equation}

The well-posedness problem of \eqref{0101oo} has been widely investigated. For example,
  Dong--Sun proved the existence of small solutions with decay-in-time to \eqref{0101oo} in the domain $\mathbb R^2\times(0,1)$ \cite{DS22,DS24}, and see also Jang--Kim's result in the domain $\mathbb T^2\times(0,1)$ in \cite{JK23}. Interested readers can refer to \cite{DWZZ18,DS22,TWZZ20} and the references cited therein for the two-dimensional case.  

Since the perturbation equations \eqref{0101oo} can be obtained from \eqref{s} by deleting the density $(\varrho+\bar{\rho})$ in \eqref{s}$_2$, we can easily record the stability results for \eqref{0101oo} as well as Theorems \ref{t} and \ref{l1}.

\section{Proof of Theorem \ref{t}}\label{p}
This section is devoted to the proof of Theorem \ref{t}. 
To begin with, we shall first recall the following local(-in-time) well-posedness result.
\begin{proposition}\label{le}
 We assume that $3<\alpha<\infty$, $\Omega$ is either a bounded $C^2$ domain  or $\Omega=\Omega_h$. Let $\mathfrak{B}$ be a positive constant,  the density profile $\bar{\rho}(x_3)$ belong to $C^2(\overline{\Omega})$, and $(\varrho^0,u^0)\in (L^2\cap W^{1,\alpha})\times (H^2\cap H_\sigma^1)$ satisfy
\begin{equation*}
 \inf_{x\in \Omega}\{\varrho^0+\bar{\rho}(x_3)\}\geqslant a 
\mbox{ and }\|\varrho^0\|_{W^{1,\alpha}}+\|u^0\|_2\leqslant \mathfrak{B}.
	\end{equation*}
	Then there exist $T>0$ (depending at most on $a$, $\alpha$, $\bar{\rho}$ and $\mathfrak{B}$) and a unique local  strong solution $(\varrho,u)$ with an associated perturbation pressure $P$  to the initial-boundary value problem of \eqref{s}  and \eqref{ibc} such that
\begin{align}
&a\leqslant \inf_{x\in \Omega}\{\varrho^0+\bar{\rho}(x_3)\} \leqslant \rho\leqslant  \sup_{x\in \Omega}\{\varrho^0+\bar{\rho}(x_3)\} , \label{26120818}\\
& \varrho\in C([0,T);W^{1,\alpha}),\ u\in C([0,T);H^2)\cap L^2(0,T;W^{2,6}), \label{2612101} \\
&u_t\in C([0,T);L^2_\sigma)\cap L^2(0,T;H_\sigma^1)\mbox{ and } 
\nabla P\in C([0,T);L^2). \label{261210}
\end{align}
If we additionally assume that $ \sup_{x\in \Omega}\{\varrho^0+\bar{\rho}(x_3)\} \leqslant b$, then 
$$ \varrho+\bar{\rho}\leqslant b. $$
\end{proposition}
\begin{proof}
Please refer to \cite[Theorem 2]{CK04} or  \cite[Section~3]{Li17} for the bounded domain, and  \cite[Proposition 10]{JJW16} for the unbounded domain.
\end{proof}  

In view of Proposition~\ref{le}, under the assumptions of Theorem \ref{t}, the initial data $(\varrho^0,u^0)$ 
uniquely define a local solution $(\varrho,u)$ with an associated perturbation pressure $P$ to  the initial-boundary value problem of \eqref{s}  and \eqref{ibc}.
Moreover,
$$a \leqslant  \rho:=\varrho+\bar{\rho}\leqslant b. $$
 To extend the local solution to the global solution, the key step is to derive the uniform-in-time  estimate \eqref{gb} satisfied by the local solution. Next we derive the desired estimates for $(\varrho,u)$. It should be noted that the notation $\Omega$ represents the bounded $C^2$ domain in the rest part of this section. 

\subsection{Construction of potential energy density}

We shall introduce an auxiliary strictly decreasing background density
to write the right-hand side of \eqref{2612111242} with the $C^2$-bounded domain $\Omega $ and $\bar{\rho}'\leqslant0$. Recalling the stability condition \eqref{20261211}, and  the definitions of $a$ and $b$  in \eqref{26121218}, there exists $\eta_0\in(0,1]$ 
such that, for any given $\eta\in (0,\eta_0]$,
\begin{align}\nonumber
& a<\bar{\rho}_{\eta}(x_3)<b,\\
\label{as}
&	-\eta-\|\bar{\rho}'\|_{L^\infty}
	\leqslant\bar{\rho}_{\eta}'(x_3)
	\leqslant-\eta<0\mbox{ on }[h_-,h_+],
\end{align}
where we have defined that
\begin{align}\label{ab}
&\bar{\rho}_{\eta}(x_3):=\bar{\rho}(x_3)-\eta x_3\in C^2([h_-,h_+]),\\
& h_-:=\inf_{x\in \Omega}\{\mbox{the third component of }x\}\mbox{ and }h_+:=\sup_{x\in \Omega}\{\mbox{the third component of }x\}\nonumber 
\end{align} 

In the following lemma, we will construct a function {$W_\eta$, referred to as a potential energy density in the physics literature \cite{HM81,L08}}, whose material derivative equals $(\varrho+\eta x_3)u_3$.
\begin{lemma}\label{pd2}
	For any given $0<\eta\leqslant\eta_0$, there exists a function $W_\eta(\rho,x_3)$ satisfying
	\begin{equation}
\label{261213}
		(\partial_t+u\cdot\nabla)W_\eta(\rho,x_3)
		=(\varrho+\eta x_3)u_3
	\end{equation}
	and
	\begin{equation}\label{pi}
\frac{\mathrm d}{\mathrm dt}\int_\Omega W_\eta(\rho,x_3)\dd=	\int_\Omega\varrho u_3\dd
.
	\end{equation}
	Moreover, $W_\eta$ satisfies, for any $\rho:=\varrho+\bar{\rho}\in[a,b]$ and for any $x_3\in[h_-,h_+]$,
	\begin{equation}\label{wb}
		\frac{|\rho-\bar{\rho}_{\eta}(x_3)|^2}{2(1+\|\bar{\rho}'\|_{L^\infty})}
		\leqslant W_\eta(\rho,x_3)
		\leqslant\frac{|\rho-\bar{\rho}_{\eta}(x_3)|^2}{2\eta}.
	\end{equation}
\end{lemma}
\begin{proof}
	Since $\bar{\rho}_{\eta}'<0$, the profile $\bar{\rho}_{\eta}$ maps $[h_-,h_+]$ bijectively onto $[\bar{\rho}_{\eta}(h_+),\bar{\rho}_{\eta}(h_-)]$. Therefore $\bar{\rho}_{\eta}^{-1}$ is well defined and Lipschitz continuous on the latter interval. Then we define
	\begin{equation*}
		\Psi_\eta(s):=
		\begin{cases}
			-\dfrac{1}{\bar{\rho}_{\eta}'(h_+)},
			&a\leqslant s<\bar{\rho}_{\eta}(h_+);\\[6pt]
			-\dfrac{1}{\bar{\rho}_{\eta}'(\bar{\rho}_{\eta}^{-1}(s))},
			& \bar{\rho}_{\eta}(h_+)\leqslant s\leqslant\bar{\rho}_{\eta}(h_-);\\[6pt]
			-\dfrac{1}{\bar{\rho}_{\eta}'(h_-)},
			& \bar{\rho}_{\eta}(h_-)<s\leqslant b.
		\end{cases}
	\end{equation*}
	It is easy to verify that $\Psi_\eta$ is Lipschitz continuous on $[a,b]$, and thus \eqref{as} yields
	\begin{equation}\label{pb}
		\frac{1}{1+\|\bar{\rho}'\|_{L^\infty}}
		\leqslant\Psi_\eta(s)\leqslant\frac1\eta,\mbox{ where }a\leqslant s\leqslant b.
	\end{equation}

Now we define that 
 \begin{equation*}
 \Phi_\eta(s):=\int_{\bar{\rho}_{\eta}(h_-)}^s\left(\int_{\bar{\rho}_{\eta}(h_-)}^{\tau}\Psi_\eta(r)\,\mathrm dr-h_-\right)\,\mathrm{d}\tau,
 \end{equation*}
thus $\Phi_\eta\in C^{2,1}([a,b])$
and $\Phi_\eta'(s)=\int_{\bar{\rho}_{\eta}(h_-)}^s\Psi_\eta(r)\,\mathrm dr-h_-$. We further define
	\begin{equation}
\label{26121114}
		W_\eta(\rho,x_3):=\Phi_\eta(\rho)-\Phi_\eta(\bar{\rho}_{\eta}(x_3))
		-\Phi_\eta'(\bar{\rho}_{\eta}(x_3))
		\bigl(\rho-\bar{\rho}_{\eta}(x_3)\bigr).
	\end{equation}
It is easy to verify that
\begin{align*}
& \partial_{y} W_\eta(\rho,y)= 
		-\Psi_\eta(\bar{\rho}_{\eta}(y))\bar{\rho}_{\eta}'(y)
		\bigl(\rho-\bar{\rho}_{\eta}(y)\bigr).
\end{align*}
Exploiting the above identity, the chain rule and \eqref{fs}$_1$, we arrive at	\begin{align}
		(\partial_t+u\cdot\nabla)W_\eta(\rho,x_3)
		&=\partial_\rho W_\eta(\rho,x_3)(\rho_t+u\cdot\nabla\rho)
		+u_3\partial_y W_\eta(\rho,y)|_{y=x_3}\notag\\
		&=-\Psi_\eta(\bar{\rho}_{\eta}(x_3))\bar{\rho}_{\eta}'(x_3)
		\bigl(\rho-\bar{\rho}_{\eta}(x_3)\bigr)u_3\notag\\
		&=\bigl(\rho-\bar{\rho}_{\eta}(x_3)\bigr)u_3=(\varrho+\eta x_3)u_3,\label{wt}
	\end{align}
which yields \eqref{261213}.
Recalling that $\diver u=0$ and $u|_{\partial\Omega}=0$, we see that
\begin{equation*}
	\int_\Omega u\cdot\nabla W_\eta(\rho,x_3)\dd=0,
	\mbox{ and } 	\int_\Omega x_3 u_3\dd
	=\int_\Omega u\cdot\nabla\left(\frac{x_3^2}{2}\right)\dd=0.
\end{equation*}
Integrating \eqref{wt} over $\Omega$ and then using the above identities, we obtain \eqref{pi}.

It remains to prove \eqref{wb}. Taylor's formula with integral remainder gives
\begin{equation}\label{k}
	W_\eta(\rho,x_3)
	=(\rho-\bar{\rho}_{\eta}(x_3))^2
	\int_0^1(1-\theta)
	\Psi_\eta\bigl(\bar{\rho}_{\eta}(x_3)+\theta(\rho-\bar{\rho}_{\eta}(x_3))\bigr)
	\,\mathrm d\theta.
\end{equation}
Since $a\leqslant \rho$, $\bar{\rho}_{\eta}(x_3)\leqslant b$, we have, for every $\theta\in[0,1]$, 
\begin{equation*}	\bar{\rho}_{\eta}(x_3)+\theta\bigl(\rho-\bar{\rho}_{\eta}(x_3)\bigr)=(1-\theta)\bar{\rho}_{\eta}(x_3)+\theta\rho\in [a,b].
\end{equation*}
Making use of \eqref{pb} and the identity $\int_0^1(1-\theta)\,\mathrm d\theta=1/2$, we deduce \eqref{wb} from \eqref{k}. The proof is complete.
\end{proof}
\begin{remark}\label{wp1}
	The construction of $\Phi_\eta$ gives
	\begin{equation*}
		\frac{\mathrm d}{\mathrm d x_3}\Phi_\eta'(\bar{\rho}_{\eta}(x_3))=\Phi_\eta''(\bar{\rho}_{\eta}(x_3))\bar{\rho}_{\eta}'(x_3)=-1,
		\ 
		\Phi_\eta'(\bar{\rho}_{\eta}(h_-))=-h_-,
	\end{equation*}
	and hence $\Phi_\eta'(\bar{\rho}_{\eta}(x_3))=-x_3$. Thus, for $\rho\in[\bar{\rho}_{\eta}(h_+),\bar{\rho}_{\eta}(h_-)]$, we obtain
\begin{align} 
W_\eta(\rho,x_3)
&=\int_{\bar{\rho}_{\eta}(x_3)}^\rho
\bigl(\Phi_\eta'(s)-\Phi_\eta'(\bar{\rho}_{\eta}(x_3))\bigr)\,\mathrm ds
=\int_{\bar{\rho}_{\eta}(x_3)}^\rho
\bigl(x_3-\bar{\rho}_{\eta}^{-1}(s)\bigr)\,\mathrm ds.\label{wp2}
\end{align}
This is the local available potential energy density relative to the reference profile $\bar{\rho}_{\eta}$, with gravity normalized to one, see \cite[(2.14)--(2.15) on p.~223]{HM81} and \cite[(1.3) on p.~416]{L08}.
\end{remark}

\subsection{Basic estimates}
Now we shall establish a lower-order estimate for $\varrho$ and $u$. 
\begin{lemma}\label{r1}
	For any fixed $0<\eta\leqslant\eta_0$, the energy $E(t)$ defined by \eqref{e} 
	satisfies \eqref{12345564} 
and
	\begin{equation}\label{ee}
		\frac{\|(\varrho,u)\|_0^2}{c}-\eta^2
		\leqslant E(t)
		\leqslant c\|u\|_0^2+\frac1{2\eta}\|\varrho+\eta x_3\|_0^2 \mbox{ for any }t\in[0,T].
	\end{equation}
It should be noted that the constant $c>0$ is independent of $\eta$.
\end{lemma}
\begin{proof}
Adding \eqref{pi} to  \eqref{2612111242} with the $C^2$-bounded domain $\Omega $ yields
\begin{equation}\label{ed}
\frac{\mathrm d}{\mathrm dt}E(t)+\|\nabla u(t)\|_0^2=0,
\end{equation}
which gives \eqref{12345564} after integration over $[0,t]$.
	
We next prove \eqref{ee}. The upper bound follows directly from \eqref{wb} and $\rho=\varrho+\bar{\rho}\leqslant b$. To obtain the lower bound, we use \eqref{wb} and $\rho\geqslant a$ to deduce
	\begin{equation*}
		E(t)\geqslant\frac {a}2\|u\|_0^2
		+\frac{1}{2(1+\|\bar{\rho}'\|_{L^\infty})}
		\|\varrho+\eta x_3\|_0^2.
	\end{equation*}
	Since $\Omega$ is bounded, we also have
	\begin{equation*}
		\|\varrho\|_0^2
		\leqslant2\|\varrho+\eta x_3\|_0^2+2\eta^2\|x_3\|_0^2
		\lesssim \|\varrho+\eta x_3\|_0^2+\eta^2.
	\end{equation*}
	Combining the above two inequalities gives
	\begin{equation*}
		\|\varrho\|_0^2+\|u\|_0^2
	\lesssim E(t)+\eta^2,
	\end{equation*}  which proves the lower bound in \eqref{ee}. Thus the proof is complete.
\end{proof}

To estimate $u$ in $H^2$ through the Stokes equations, we first establish an energy estimate for $u_t$. We define
\begin{equation}\label{y}
	Y(t):=\frac12\int_\Omega
	\bigl(\rho|u_t|^2-\bar{\rho}'|u_3|^2\bigr)\dd.
\end{equation}
Then the bounds $a\leqslant\rho\leqslant b$ and \eqref{20261211} imply
\begin{equation}\label{ey}
	\|u_t\|_0
	\lesssim  \sqrt{Y}(t)
	\lesssim \|u_t\|_0+\|u_3\|_0.
\end{equation}

\begin{lemma}\label{te}
	For any $t\in[0,T]$, we have
	\begin{align}		\label{u}
		Y'(t)+\frac34\|\nabla u_t\|_0^2
		\lesssim {}&\|u\|_2\|\nabla u_t\|_0^2+\bigl(\|u\|_2^4+\|\varrho\|_0^{4/3}\bigr)
		\|\nabla u\|_0^2.
	\end{align}
	It should be noted that the constant $c$ appearing in $\lesssim $ is independent of $\eta$.
\end{lemma}
\begin{proof} 
In view of the regularity of $(\varrho,u,P)$ stated in \eqref{2612101} and \eqref{261210}, we deduce from  \eqref{s}$_2$ that
\begin{align}\nonumber
&	\frac12\frac{\mathrm d}{\mathrm dt}\int_{\Omega}\rho|u_t|^2\dd +\|\nabla u_t\|_0^2
\\
&=  \langle (\rho u_t)_t,u_t\rangle_{( H^1_\sigma)^*\times H^1_\sigma}- \frac{1}{2}\int \varrho_t|u_t|^2\dd +\|\nabla u_t\|_0^2\nonumber \\
&=\int_{\Omega}\bigl(\rho_t(-\bu_t-\bu\cdot\nabla\bu)-\rho\bu_t\cdot\nabla\bu -\rho_t\e\bigr)\cdot u_t \dd \label{ds}=:\sum_{i=1}^4\mathcal{N}_i
\end{align}
and $\|\sqrt{\rho}u_t\|_0\in C^0([0,T])$, please refer to \cite[Remark 6]{CK04} for the details.
We next estimate the last four terms in \eqref{ds} in sequence. 

Exploiting \eqref{fs}$_1$, \eqref{26120818}, the integration by parts and the Poincar\'e's and Sobolev's inequalities, we obtain
\begin{align*}
	\mathcal{N}_1
	=-2\int_\Omega\rho(u\cdot\nabla u_t)\cdot u_t\dd \lesssim \|u\|_{L^3}\|\nabla u_t\|_0\|u_t\|_{L^6}\lesssim \|u\|_2\|\nabla u_t\|_0^2.
\end{align*}

Similarly, making use of \eqref{fs}$_1$, the integration by parts and H\"older's,  Poincar\'e's and Young's inequalities, we can obtain
\begin{align*}
	\mathcal{N}_2
	&=-\int_\Omega\rho u\cdot\nabla
	\bigl((u\cdot\nabla u)\cdot u_t\bigr)\dd \\
	&\lesssim \|u\|_{L^6}
	\bigl(\|\nabla u\|_{L^6}\|\nabla u\|_0
	+\|u\|_{L^6}\|\nabla^2u\|_0\bigr)\|u_t\|_{L^6}+ \|u\|_{L^6}^2\|\nabla u\|_{L^6}\|\nabla u_t\|_0\\
	&\lesssim \|u\|_2^2\|\nabla u\|_0\|\nabla u_t\|_0 \leqslant\frac18\|\nabla u_t\|_0^2
	+c\|u\|_2^4\|\nabla u\|_0^2
\end{align*}
and
\begin{equation*}
	\mathcal{N}_3\lesssim \|u_t\|_0\|\nabla u\|_{L^3}\|u_t\|_{L^6}
	\lesssim \|u\|_2\|\nabla u_t\|_0^2.
\end{equation*}

Obviously,
\begin{equation*}
	\|\varrho\|_{L^3}
	\leqslant\|\varrho\|_0^{2/3}\|\varrho\|_{L^\infty}^{1/3}
	\lesssim \|\varrho\|_0^{2/3},
\end{equation*}
thus  it follows from \eqref{s}$_1$, the above estimate and the integration by parts that
\begin{align}
	\mathcal{N}_4
	&=\int_\Omega
	\bigl(u\cdot\nabla\varrho+\bar{\rho}'u_3\bigr)\partial_tu_3\dd
\nonumber \\
	&=\frac12\frac{\mathrm d}{\mathrm dt}
	\int_\Omega\bar{\rho}'|u_3|^2\dd
	-\int_\Omega\varrho u\cdot\nabla\partial_tu_3\dd \nonumber \\
	 	&\leqslant\frac12\frac{\mathrm d}{\mathrm dt}
	\int_\Omega\bar{\rho}'|u_3|^2\dd
	+\|\varrho\|_{L^3}\|u\|_{L^6}\|\nabla u_t\|_0\nonumber \\
	&\leqslant\frac12\frac{\mathrm d}{\mathrm dt}
	\int_\Omega\bar{\rho}'|u_3|^2\dd
	+\frac18\|\nabla u_t\|_0^2
	+c\|\varrho\|_0^{4/3}\|\nabla u\|_0^2. 
\label{2612132151}
\end{align} 
Substituting the above estimates of $\mathcal{N}_1$--$\mathcal{N}_4$ into \eqref{ds} and then using the definition \eqref{y}, we obtain \eqref{u}.
\end{proof}
\subsection{Global well-posedness}\label{26121222245}
Combining the preceding energy estimates with the Stokes estimate, we obtain the following uniform-in-time estimate.
\begin{proposition}\label{ap}
Let $(\varrho,u,P)$ be the local solution mentioned after Proposition \ref{le} and assume that the initial data satisfy
$$\|\varrho^0\|_0+\|u^0\|_2\leqslant\varepsilon  ,$$
then it holds that, for sufficiently small $\varepsilon $,    
	\begin{align}
		&\sup_{0\leqslant t\leqslant T}
		\{\|(\varrho,u_t,\nabla P)(t)\|_0^2
		+\|u(t)\|_2^2\}  +\int_0^T
	\|(u,u_t)\|_1^2\dt
		\lesssim  \|\varrho^0\|_0+\|u^0\|_2^2.
		\label{fb}
	\end{align}
\end{proposition}
\begin{proof}
	If $(\varrho^0,u^0)=(0,0)$, then $(\varrho,u)=(0,0)$ is a solution of \eqref{s}--\eqref{ibc} and \eqref{fb} follows immediately. We therefore assume that $(\varrho^0,u^0)\neq(0,0)$.
	
	Adding \eqref{u} to \eqref{ed} and then integrating the resulting inequality over $[0,t]$, we obtain
	\begin{align}
		&E(t)+Y(t)+\int_0^t
		\left(\|\nabla u\|_0^2+\frac34\|\nabla u_t\|_0^2\right)\mathrm{d}\tau\notag\\
		&\lesssim E(0)+Y(0)
		+\int_0^t\bigl(\|u\|_2^4+\|\varrho\|_0^{4/3}\bigr)\|\nabla u\|_0^2\mathrm{d}\tau
		+\int_0^t\|u\|_2\|\nabla u_t\|_0^2\mathrm{d}\tau.
		\label{c1}
	\end{align}
	We next estimate the initial terms $E(0)$ and $Y(0)$ in \eqref{c1}. 

Taking the $L^2$ inner product of \eqref{s}$_2$ with $u_t$ and then using $\diver u_t=0$, we find that
	\begin{align*}
		\|\sqrt{\rho}\,u_t\|_0^2
		=\int_\Omega\bigl(\Delta u-\varrho\e-\rho u\cdot\nabla u\bigr)\cdot u_t\dd,
	\end{align*}
which implies
	\begin{align*}
		\|\sqrt{\rho}\,u_t\|_0^2
		\lesssim \bigl(\|\varrho\|_0^2+\|u\|_2^2+\|u\|_2^4\bigr).
	\end{align*}
	Taking $t\to0^+$ in the above estimate yields
	\begin{align}\label{ia}
		\limsup_{t\to0^+}\|\sqrt{\rho(t)}\,u_t(t)\|_0^2
		\lesssim  \|\varrho^0\|_0^2+\|u^0\|_2^2+\|u^0\|_2^4.
	\end{align}
Therefore it follows from \eqref{ey} and \eqref{ia} that
\begin{align}
Y(0)\lesssim  \|\varrho^0\|_0^2+\|u^0\|_2^2+\|u^0\|_2^4.
\label{2612132244}
\end{align}

The upper bound in \eqref{ee} and the boundedness of $\Omega$ also imply
		\begin{align*}
			E(0)\lesssim \|u^0\|_0^2+ \|\varrho^0+\eta x_3\|_0^2/{2\eta}
			\lesssim  \|u^0\|_2^2+{\eta}^{-1}{\|\varrho^0\|_0^2}+\eta .
		\end{align*}
For sufficiently small $\varepsilon$, we combine the above two estimates of $E(0)$ and $Y(0)$ and then use $0<\eta\leqslant\eta_0\leqslant1$ to obtain
	\begin{align}
		E(0)+Y(0)
		\lesssim \|u^0\|_2^2+{\eta}^{-1}{\|\varrho^0\|_0^2}+\eta.
		\label{ie}
	\end{align}Now let $\eta$ be given by \eqref{ac}. 
Obviously $\eta\in (0,\eta_0]$ for sufficiently small $\varepsilon$. Since $\|\varrho^0\|_0^2/\eta\leqslant\|\varrho^0\|_0$, the estimate \eqref{ie} gives
	\begin{align}
		E(0)+Y(0)\lesssim \eta.
		\label{sie}
	\end{align}
	
	To control the velocity in $H^2$, we shall rewrite \eqref{s}$_2$  and \eqref{s}$_3$ as the following Stokes equations in $\Omega$: 
	\begin{align}
\label{2612132154}
\begin{cases}
\nabla P-\Delta u=   -\varrho\e-\rho(u_t+u\cdot\nabla u),\\
\mathrm{div}u=0.
\end{cases}
	\end{align}
 We apply the classical regularity theorem of Stokes equations with no-slip boundary condition 
(see \cite[Theorem~IV.6.1(a) on p.~284]{G11})  to \eqref{s}$_2$ and then use the density bounds to obtain
	\begin{align}
		\|u\|_2+\|\nabla P\|_0
		&\lesssim \|\varrho\|_0
		+\|u_t\|_0+\|u\|_{L^\infty}\|\nabla u\|_0 \notag\\
		&\lesssim \|\varrho\|_0+ \|u_t\|_0+\|u\|_2^2 .
		\label{es}
	\end{align}
Making use of  \eqref{ee},  \eqref{ey}, \eqref{sie} and \eqref{es}, we infer from \eqref{c1} that, for any $t\in[0,T]$,
 \begin{align}
 &\sup_{0\leqslant \tau\leqslant t}
 \{\|(\varrho,u_t,\nabla P)(\tau)\|_0^2+\|u(\tau)\|_2^2\}
 +\int_0^t\bigl(\|\nabla u\|_0^2+\|\nabla u_t\|_0^2\bigr)\mathrm{d}\tau\notag\\
 &\quad\leqslant c\left( \eta+ \sup_{0\leqslant \tau\leqslant t}\{\|u(\tau)\|_2^4\}
 + \int_0^t
 \bigl(\|u\|_2^4+\|\varrho\|_0^{4/3}\bigr)\|\nabla u\|_0^2\mathrm{d}\tau+ \int_0^t\|u\|_2\|\nabla u_t\|_0^2\mathrm{d}\tau\right),
 \label{c2}
\end{align}
where $c\geqslant1$ is fixed throughout the rest of the proof.

To close \eqref{c2}, we choose $\delta\in(0,1)$ sufficiently small such that
\begin{align*}
c\bigl(\delta+\delta^{1/2}+\delta^2+\delta^{2/3}\bigr)\leqslant 1/2,
\end{align*}
and then choose $\varepsilon\in(0,1)$ such that
\begin{align*}
  \varepsilon+\varepsilon^2
\leqslant {\delta}/{4c} .
\end{align*}
	Define
	\begin{align}
		T^*:=\sup\left\{t\in[0,T]~\left|~
		\sup_{0\leqslant \tau\leqslant t}
	\{\|\varrho(\tau)\|_0^2+\|u(\tau)\|_2^2\}<\delta\right\}\right..
		\label{b2}
	\end{align}
	The smallness of the initial data and the continuity of the solution $(\varrho,u)$ ensure that $T^*>0$. 

By the definition \eqref{b2} and continuity, we obtain 
		\begin{align*}
			&\sup_{0\leqslant \tau\leqslant t}
		\{\|(\varrho,u_t,\nabla P)(\tau)\|_0^2+\|u(\tau)\|_2^2\}
			+\int_0^t\|\nabla (u,u_t)\|_0^2\mathrm{d}\tau\\
			&\quad\leqslant c\left( \eta+\delta\sup_{0\leqslant \tau\leqslant t}\{\|u(\tau)\|_2^2\}
			+(\delta^{2/3}+\delta^2)\int_0^t\|\nabla u\|_0^2\mathrm{d}\tau
			+\delta^{1/2}\int_0^t\|\nabla u_t\|_0^2\mathrm{d}\tau\right)
		\end{align*} for any $t\in[0,T^*]$.
 Consequently, the choice of $\delta$ allows us to absorb the last three terms into the left-hand side, and thus it holds that
	\begin{align}
		&\sup_{0\leqslant \tau\leqslant t}
		\{\|(\varrho,u_t,\nabla P)(\tau)\|_0^2+\|u(\tau)\|_2^2\}  
+\int_0^t\|\nabla (u, u_t)\|_0^2\mathrm{d}\tau
		\leqslant2 c\eta
		\label{bb}
	\end{align} for any $t\in[0,T^*]$.
	In particular, the choice of $\varepsilon$ implies
	\begin{align*}
		\sup_{0\leqslant t\leqslant T^*}
		\{\|\varrho(t)\|_0^2+\|u(t)\|_2^2\}
		\leqslant2 c\eta
		\leqslant2c(\varepsilon+\varepsilon^2)
		\leqslant {\delta}/{2},
	\end{align*}
where we have used the following relation in the second inequality
$$\eta \leqslant  \|\varrho^0\|_0+\|u^0\|_2 \varepsilon\leqslant  \varepsilon+\varepsilon^2. $$
Obviously, the above estimate contradicts the definition \eqref{b2} for $T^*<T$. Hence $T^*=T$, and thus the estimate \eqref{bb}, together with \eqref{ac} and Poincar\'e's inequality, yields \eqref{fb}.
\end{proof}

Now we further derive higher-order regularity estimates for the local solutions. 
\begin{proposition}\label{apasdfa}
Let $\alpha>3$ and $(\varrho,u)$ be the solution mentioned in Proposition \ref{ap} with sufficiently small $\varepsilon$, 
then it holds that
\begin{align}
 \sup_{0\leqslant t\leqslant T}\{\|\nabla \varrho(t)\|_{L^\alpha}^2\}+
\int_0^T\left(\|\nabla u\|_{L^\infty}^2+ \|u\|_{W^{2,6}}^2+\|\nabla P\|_{L^6}^2\right)\dt\leqslant c(T)(\|\nabla \varrho^0\|_{L^{\alpha}}^2+1).\label{ftdsaf} 
	\end{align}
\end{proposition}
\begin{proof}
Applying a classical regularity theorem of Stokes equations with no-slip boundary condition  to \eqref{2612132154}, we obtain
\begin{align}
\|u\|_{W^{2,6}}+\|\nabla P\|_{L^6}
	&\lesssim \|\varrho\|_{L^6}
	+ \|u_t\|_{L^6}
	+\|u\|_{L^\infty}\|\nabla u\|_{L^6}\nonumber \\
	&\lesssim \|\varrho\|_0^{1/3}\|\varrho\|_{L^\infty}^{2/3}+\|\nabla u_t\|_0
	+\|u\|_2^2 \nonumber \\
	&\lesssim\|\varrho\|_0^{1/3}
	+ \|\nabla u_t\|_0+ \|u\|_2^2.
\label{26121315420}
	\end{align} 

Using H\"older's inequality, the embedding $W^{2,6}\hookrightarrow W^{1,\infty}$, the above estimate and \eqref{fb}, we obtain
\begin{align}
	\int_0^T\| u\|_{W^{1,\infty}}\dt
	\lesssim&\int_0^T\| u\|_{W^{2,6}}\dt
	\notag\\
	\lesssim& T^{1/2}
	\left(\int_0^T\|\nabla u_t\|_0^2\dt\right)^{1/2}
+T\sup_{0\leqslant t\leqslant T}
	\{\|\varrho(t)\|_0^{1/3}+\|u(t)\|_2^2\}\nonumber \\
\lesssim  &T^{1/2}+T .
	\label{cll2}
\end{align}
Applying $\nabla$ to \eqref{s}$_1$, we obtain
\begin{align*}
	\partial_t\nabla\varrho+u\cdot\nabla(\nabla\varrho)
	=-\nabla u\nabla\varrho
	-\bar{\rho}'\nabla u_3-\bar{\rho}''u_3\e.
\end{align*}
Taking the $L^2$ inner products of the above equation with $|\nabla\varrho|^{\alpha-2}\nabla\varrho$ with $\alpha\geqslant 2$, and then using $\diver u=0$ and $u|_{\partial\Omega}=0$, we find that
\begin{align*}
    \frac1\alpha\frac{\mathrm d}{\mathrm dt}\|\nabla\varrho\|_{L^\alpha}^\alpha
    &=-\int_\Omega(\nabla u\cdot\nabla\varrho)
    \cdot|\nabla\varrho|^{\alpha-2}\nabla\varrho\dd-\int_\Omega(\bar\rho'\nabla u_3+\bar\rho''u_3\mathbf e^3)
    \cdot|\nabla\varrho|^{\alpha-2}\nabla\varrho\dd\\
    &\lesssim\|\nabla u\|_{L^\infty}\|\nabla\varrho\|_{L^\alpha}^\alpha
    +\|u_3\|_{W^{1,\alpha}}
    \|\nabla\varrho\|_{L^\alpha}^{\alpha-1}\\
    &\lesssim\|\nabla u\|_{L^\infty}\|\nabla\varrho\|_{L^\alpha}^\alpha
    +\|u\|_1^{2/\alpha}\| u\|_{W^{1,\infty}}^{1-2/\alpha}
    \|\nabla\varrho\|_{L^\alpha}^{\alpha-1}\\
    &\lesssim\|\nabla u\|_{L^\infty}\|\nabla\varrho\|_{L^\alpha}^\alpha
    +\bigl(\|u\|_1+\|u\|_{W^{1,\infty}}\bigr)
    \|\nabla\varrho\|_{L^\alpha}^{\alpha-1},
\end{align*}
where we have used the Poincar\'e, interpolation and Young inequalities.
Applying Gronwall's inequality and using \eqref{fb} and \eqref{cll2}, we obtain
\begin{align}
    \sup_{0\leqslant t\leqslant T}\{\|\nabla\varrho(t)\|_{L^\alpha}\}
    &\lesssim \left(\|\nabla\varrho^0\|_{L^\alpha}
    +\int_0^T\bigl(\|u\|_1
    +\| u\|_{W^{1,\infty}}\bigr)\dt\right)
    e^{c\int_0^T\|\nabla u\|_{L^\infty}\dt}\nonumber \\
    &\lesssim \bigl(\|\nabla\varrho^0\|_{L^\alpha}
    +T^{1/2}+T\bigr)
   e^{c(T^{1/2}+T)}\nonumber \\
    &\leqslant c(T)(1+\|\nabla\varrho^0\|_{L^\alpha}) . 
\label{2612131447}
\end{align} 

Finally, recalling \eqref{fb} and \eqref{26121315420}, we have 
$$
\int_0^T\left(\|\nabla u\|_{L^\infty}^2+ \|u\|_{W^{2,6}}^2+\|\nabla P\|_{L^6}^2\right)\mathrm{d}t
\leqslant c(T),$$
which, together with \eqref{2612131447}, implies \eqref{ftdsaf}. This completes the proof.
\end{proof}
	
Exploiting Propositions  \ref{le}--\ref{apasdfa}, we extend the local solution $(\varrho,u)$ to a global solution. Moreover, the global solution $(\varrho,u)$ satisfies the regularity \eqref{tc} and the boundedness  \eqref{2612081s8} with the $C^2$-bounded domain $\Omega$, and the solution is uniquely defined due to the uniqueness of local solutions in Proposition  \ref{le}. Since the estimate \eqref{fb} is uniform with respect to $T$, the global solution $(\varrho,u)$ also satisfies \eqref{gb}.

\subsection{Large-time behavior}\label{2612122248}
Now we further verify that the global solution $(\varrho,u)$ mentioned above satisfies the asymptotic stability \eqref{vd}--\eqref{26121022} in sequence. 

Using Poincar\'e's inequality, we obtain
	\begin{align*}
		\left|\frac{\mathrm d}{\mathrm dt}\|u\|_1^2\right|
		&=2\left|\int_\Omega
		\bigl(u\cdot u_t+\nabla u:\nabla u_t\bigr)\dd\right|
		\lesssim \| u\|_1\| u_t\|_1.
	\end{align*}
Integrating the above estimate in time and then using H\"older's inequality and \eqref{gb}, we deduce that
	\begin{align*}
		\int_0^\infty
		\left|\frac{\mathrm d}{\mathrm dt}\|u\|_1^2\right|\dt
		&\lesssim 
		\left(\int_0^\infty\|u\|_1^2\dt\int_0^\infty\|u_t\|_1^2\dt\right)^{1/2}
		<\infty.
	\end{align*}
	For any $t>s\geqslant0$, exploiting the Newton--Leibniz formula and the absolute continuity of integrals, we obtain that
	\begin{align}
\label{26121022sfa}
		\bigl|\|u(t)\|_1^2-\|u(s)\|_1^2\bigr|
		\leqslant\int_s^t\left|\frac{\mathrm d}{\mathrm d\tau}\|u(\tau)\|_1^2\right|\,\mathrm d\tau
		\leqslant\int_s^\infty\left|\frac{\mathrm d}{\mathrm d\tau}\|u(\tau)\|_1^2\right|\,\mathrm d\tau
		\to0\text{ as }s\to\infty.
	\end{align}

Recalling that 
	\begin{align*}
		\int_0^\infty\|u\|_1^2\dt <\infty,
	\end{align*}
thus there exists a sequence $\{t_n\}_{n=1}^\infty$ such that 
\begin{align*}
		u(t_n)\to \mathbf{0}\mbox{ in }H^1,
	\end{align*}
which, together with \eqref{26121022sfa}, yields
$$ \|u(t)\|_1^2 \leqslant \bigl|\|u(t)\|_1^2-\|u(t_n)\|_1^2\bigr|+\|u(t_n)\|_1^2\to 0.$$
Therefore \eqref{vd} holds.
	
	We turn to prove \eqref{ad}. Recalling the first identity in \eqref{2612132151} and the definition of $Y(t)$, we can deduce from  \eqref{ds} that
	\begin{align*}
		Y'+\|\nabla u_t\|_0^2
		=\mathcal{N}_1+\mathcal{N}_2+\mathcal{N}_3-\int_\Omega\varrho u\cdot\nabla\partial_tu_3\dd.
	\end{align*}
	Recalling the estimates of $\mathcal{N}_1$, $\mathcal{N}_2$, $\mathcal{N}_3$ and the estimate of  $-\int_\Omega\varrho u\cdot\nabla\partial_tu_3\dd$ in \eqref{2612132151}, and then using \eqref{gb}, we get
	\begin{align}
		|Y'|
		&\lesssim (1+\|u\|_2)\|\nabla u_t\|_0^2
		+\bigl(\|u\|_2^4+\|\varrho\|_0^{4/3}\bigr)\|\nabla u\|_0^2\notag\\
		&\lesssim \|\nabla u_t\|_0^2+\|\nabla u\|_0^2 .
		\label{ya}
	\end{align}
	Integrating \eqref{ya} and then using \eqref{gb}, we obtain
	\begin{align*}
		\int_0^\infty|Y'(t)|\dt
		\lesssim \int_0^\infty
	 \|\nabla(u, u_t)\|_0^2\dt<\infty.
	\end{align*}
	Hence $Y(t)$ has a finite limit as $t\to\infty$. Moreover, \eqref{ey} and Poincar\'e's inequality give
	\begin{align*}
		0\leqslant Y(t)	\lesssim \|(u_3, u_t)(t)\|_0^2\lesssim \|\nabla (u, u_t)(t)\|_0^2\mbox{ a.e. in }\mathbb{R}^+.
	\end{align*}
Recalling the estimate \eqref{gb}, we see that $Y\in L^1(0,\infty)$, and thus $Y(t)\to0$ as $t\to\infty$. Using the lower bound in \eqref{ey}, we obtain \eqref{ad}.

Applying $\mathbb P$ to the momentum equation \eqref{s}$_2$ yields
	\begin{align*}
		\mathbb P\bigl(\varrho\e-\Delta u\bigr)
		=-\mathbb P\bigl(\rho(u_t+u\cdot\nabla u)\bigr).
	\end{align*}
	Using the Sobolev embedding $H^2\hookrightarrow L^\infty$ and \eqref{gb}, we deduce
	\begin{align}
		\|\mathbb P\bigl(\varrho\e-\Delta u\bigr)\|_0
		&\lesssim\|u_t\|_0
		+\|u\|_{L^\infty}\|\nabla u\|_0\lesssim \|(u_t,\nabla u)\|_0 .
		\label{srb}
	\end{align}	
	Finally, the strong convergence behaviors \eqref{vd} and \eqref{ad} imply that the right-hand side of \eqref{srb} tends to zero as $t\to\infty$. Hence \eqref{26121022} holds.

\subsection{Stability of time sequences}\label{dddddd}
To complete the proof of Theorem \ref{t}, we shall establish the stability of time sequences of $\varrho$ and relevant properties of the limit functions stated in \eqref{hm}.
	Obviously the time-sequence convergence \eqref{hs} follows immediately from the uniform-in-time estimate of $\varrho$ in \eqref{gb}.  
	We next shall prove that $\varrho_\infty$ satisfies \eqref{hm} and the existence of $P_\infty$. 

By \eqref{vd}, for any $\boldsymbol\phi\in C_0^\infty(\Omega;\mathbb R^3)$, we have, as $t\to\infty$,
	\begin{align}
		\left|\int_\Omega\Delta u(t)\cdot\boldsymbol\phi\dd\right|
		=\left|\int_\Omega\nabla u(t):\nabla\boldsymbol\phi\dd\right|
		\leqslant\|\nabla u(t)\|_0\|\nabla\boldsymbol\phi\|_0\to0.
		\label{ltd}
	\end{align}
	Combining \eqref{ltd} with the  uniform-in-time  bound  of $\|u\|_2^2$ in \eqref{gb} and the density of $C_0^\infty(\Omega;\mathbb R^3)$ in $L^2(\Omega;\mathbb R^3)$, we obtain
\begin{align}
\Delta u(t)\rightharpoonup \mathbf{0}\text{ in }L^2
\text{ as }t\to\infty.
\label{lwd}
	\end{align}
	The Helmholtz decomposition is orthogonal in $L^2$ \cite[Theorem~III.1.1 on p.~145]{G11}, so $\mathbb P$ is self-adjoint. Thus, for any $\boldsymbol\phi\in L^2(\Omega;\mathbb R^3)$, we have
	\begin{align*}
		\left|\int_\Omega\mathbb P(\varrho_\infty\e)\cdot\boldsymbol\phi\dd\right|
		&=\lim_{n\to\infty}\left|\int_\Omega\mathbb P(\varrho(t_n)\e)\cdot\boldsymbol\phi\dd\right|\\
		&\leqslant\lim_{n\to\infty}\left(
		\|\mathbb P(\varrho(t_n)\e-\Delta u(t_n))\|_0\|\boldsymbol\phi\|_0
		+\left|\int_\Omega\Delta u(t_n)\cdot\mathbb P\boldsymbol\phi\dd\right|
		\right)=0,
	\end{align*}
	where we have used \eqref{26121022}, \eqref{hs}  and \eqref{lwd}. Therefore
$$ \mathbb P(\varrho_\infty\e)=\mathbf{0}.$$

 The Helmholtz decomposition \cite[Theorem~III.1.1 on p.~145]{G11} gives $P_\infty$ with $\nabla P_\infty\in L^2$ such that
	\begin{align*}
		\varrho_\infty\e
		= \mathbb P(\varrho_\infty\e)-\nabla P_\infty,
	\end{align*}
	and therefore
	\begin{align}
		\|\nabla P_\infty+\varrho_\infty\e\|_0
		=\|\mathbb P(\varrho_\infty\e)\|_0=0.
		\label{pw}
	\end{align}
Thus we obtain \eqref{hl1}.

Using $\curl\nabla P_\infty=0$ and \eqref{pw}, we further obtain
\begin{align*}
\|(\partial_2\varrho_\infty,-\partial_1\varrho_\infty,0)\|_{H^{-1}}
&=\|\curl(\varrho_\infty\e)\|_{H^{-1}}=\|\curl(\nabla P_\infty+\varrho_\infty\e)\|_{H^{-1}}\\ 
&\lesssim \|\nabla P_\infty+\varrho_\infty\e\|_0=0,
\end{align*}
which proves
\begin{align}
\label{26121200}
(\partial_2\varrho_\infty,-\partial_1\varrho_\infty,0)=\mathbf{0}\text{ in }H^{-1}.
\end{align}
 
Finally, integrating \eqref{fs}$_1$ over $\Omega$ and then using $\diver u=0$ and $u|_{\partial\Omega}=0$, we obtain, for $t\geqslant0$, $\int_\Omega\rho(t)\dd=\int_\Omega\rho^0\dd$. Substituting $\rho=\bar{\rho}+\varrho$ and $\rho^0=\bar{\rho}+\varrho^0$ yields
\begin{align}
	\int_\Omega\varrho(t)\dd=\int_\Omega\varrho^0\dd.
	\label{mc}
\end{align}
Noting that $1\in L^2$, then combining \eqref{mc} with \eqref{hs} yields
\begin{align*}
	\int_\Omega\varrho_\infty\dd
	=\lim_{n\to\infty}\int_\Omega\varrho(t_n)\dd
	=\int_\Omega\varrho^0\dd,
\end{align*}
which, together with \eqref{26121200}, yields \eqref{hm}. This completes the proof of Theorem~\ref{t}.

\section{Proof of Theorem \ref{l1}}\label{l3} 

In view of Proposition~\ref{le}, under the assumptions of Theorem \ref{l1}, the initial data $(\varrho^0,u^0)$ 
uniquely define a local solution $(\varrho,u)$ with an associated perturbation pressure $P$ to  the initial-boundary value problem of \eqref{s}  and \eqref{ibc} defined on $\Omega_h\times [0,T]$.
Moreover,
$$a \leqslant  \rho:=\varrho+\bar{\rho}\leqslant b. $$
 To extend the local solution to the global solution, the key step is to also derive the uniform-in-time  estimate \eqref{lg} satisfied by the local solution. Next we derive the desired estimates for $(\varrho,u)$. It should be noted that the notation $\Omega$ represents the slab domain $\Omega_h$ in the rest part of this section. 

To begin with, we shall construct a potential energy density on the slab domain.
Motivated by \eqref{wp2}, we construct the potential energy density directly from $\bar{\rho}$, since the shift $\eta x_3$ in \eqref{ab} does not belong to $L^2$.
\begin{lemma}\label{lp1}
	There exists a function $W(\rho,x_3)$ satisfying
	\begin{align}
		&(\partial_t+u\cdot\nabla)W(\rho,x_3)
		=\varrho u_3,\label{lwt}\\
		&\frac{\mathrm d}{\mathrm dt}\int_{\Omega}W(\rho,x_3)\dd=\int_{\Omega}\varrho u_3\dd,
		\label{lpi}
	\end{align}
	and
	\begin{align}
	\varrho^2\lesssim  W(\rho,x_3)\lesssim |\varrho|\mbox{ for all }\rho\in[a,b]\mbox{ and }x_3\in[h_-,h_+].
		\label{lpb}
	\end{align}
	Moreover, 
	\begin{align}
		W(\rho,x_3)\lesssim \varrho^2\mbox{ for any }\bar{\rho}'<0\mbox{ on }[h_-,h_+].
		\label{lpsb}
	\end{align}
\end{lemma}
\begin{proof}
	To adapt the integral representation \eqref{wp2} to values of $\rho$ outside $[\bar{\rho}(h_+),\bar{\rho}(h_-)]$, we first extend $\bar{\rho}$ to $\mathbb R$ by
\begin{align}\label{r2}
\widetilde{\rho}(x_3):=
\begin{cases}
\bar{\rho}(h_-)-(x_3-h_-), & x_3<h_-;\\
\bar{\rho}(x_3), & h_-\leqslant x_3\leqslant h_+;\\
\bar{\rho}(h_+)-(x_3-h_+), & x_3>h_+.
\end{cases}
\end{align}
It is easy to verify that $\widetilde{\rho}$  attains every value in $[a,b]$, and is non-increasing and Lipschitz continuous, i.e.
$$ |\widetilde{\rho}(s)-\widetilde{\rho}(\tau)|\leqslant L|s-\tau|\mbox{ for any }s,\ \tau\in \mathbb{R}, $$
where we have defined that 
$$L:=\max\{1,\|\bar{\rho}'\|_{L^\infty}\}.$$

For each $s\in[a,b]$, we then define
\begin{align}
\zeta(s):=\min\{y\in\mathbb R~|~\widetilde{\rho}(y)=s\}.
\label{lz}
\end{align}
In view of the definition of $\widetilde{\rho}$, it is easy to see that $\zeta$ is a decreasing function and 
\begin{align}
\widetilde{\rho}(\zeta(s))=s.
\label{lsdfsz}
\end{align}
Now we define the potential energy density on ${\Omega}$ by
\begin{align}
W(\rho,x_3):=\int_{\bar{\rho}(x_3)}^\rho
\bigl(x_3-\zeta(s)\bigr)\,\mathrm ds.
\label{lp2}
\end{align}
As in the derivation of \eqref{wt}, we use \eqref{fs}$_1$ to obtain
\begin{align}\notag
(\partial_t+u\cdot\nabla)W(\rho,x_3)
&=u_3\partial_y W(\rho,y)|_{y=x_3}\\ \nonumber
&=u_3\left(
\int_{\bar{\rho}(x_3)}^\rho 1\,\mathrm ds
-\bar{\rho}'(x_3)\bigl(x_3-\zeta(\bar{\rho}(x_3))\bigr)
\right)\\ \label{lwtc}
&=\varrho u_3-u_3\bar{\rho}'(x_3)\bigl(x_3-\zeta(\bar{\rho}(x_3))\bigr).
\end{align}
In the case $x_3\in\{y\in[h_-,h_+]~|~\bar{\rho}'(y)<0\}$, the strict decrease of $\widetilde{\rho}$ near $x_3$ gives $\zeta(\bar{\rho}(x_3))=x_3$ by \eqref{lz}. 
In the case $x_3\in\{y\in[h_-,h_+]~|~\bar{\rho}'(y)=0\}$, we have
	 $$\bar{\rho}'(x_3)\bigl(x_3-\zeta(\bar{\rho}(x_3))\bigr)=0.$$ 
	 Thus the last term on the right-hand side of \eqref{lwtc} vanishes in both cases, which proves \eqref{lwt}. 

Integrating \eqref{lwt} over ${\Omega}$, and then making use of integration by parts, $\diver u=0$ and $u|_{\partial{\Omega}}=0$,  we immediately obtain \eqref{lpi}. We next prove the bounds \eqref{lpb} and \eqref{lpsb}. 

By \eqref{lz} and the Lipschitz continuity of $\widetilde{\rho}$, we have, for $s\in[a,b]$ and $x_3\in[h_-,h_+]$,
\begin{align}\label{lhlb}
	|s-\bar{\rho}(x_3)|
	=|\widetilde{\rho}(\zeta(s))-\widetilde{\rho}(x_3)|
	\leqslant L|x_3-\zeta(s)|.
\end{align}
Exploiting \eqref{lsdfsz}, $\widetilde{\rho}(x_3)=\bar{\rho}(x_3)$ and the monotonicity of $\widetilde{\rho}$, we see that  $x_3-\zeta(s)$ has the same sign as $s-\bar{\rho}(x_3)$ whenever $s\ne\bar{\rho}(x_3)$ and hence we have from \eqref{lhlb} that
\begin{align*}
	\frac{x_3-\zeta(s)}{s-\bar{\rho}(x_3)}\geqslant\frac1L.
\end{align*}
Since $s-\bar{\rho}(x_3)$ has the same sign as $\rho-\bar{\rho}(x_3)$ for $s$ strictly between the integration limits, we obtain from \eqref{lp2}
 \begin{align}\label{l4}
 	W(\rho,x_3)
 	&=\int_{\bar{\rho}(x_3)}^\rho
 	\frac{x_3-\zeta(s)}{s-\bar{\rho}(x_3)}
 	\bigl(s-\bar{\rho}(x_3)\bigr)\,\mathrm ds\geqslant\frac1L\int_{\bar{\rho}(x_3)}^\rho
 	\bigl(s-\bar{\rho}(x_3)\bigr)\,\mathrm ds
 	=\frac{\varrho^2}{2L},
 \end{align}
which proves the lower bound in \eqref{lpb}. 
 
For the upper bound, the definitions of $a$ and $b$ in  \eqref{26121218} give $a<\bar{\rho}(h_+)\leqslant\bar{\rho}(h_-)<b$, so the definitions \eqref{r2} and \eqref{lz} yield
\begin{align}
	\zeta(b)=h_-+\bar{\rho}(h_-)-b\mbox{ and }
	\zeta(a)=h_++\bar{\rho}(h_+)-a.
	\label{zb}
\end{align}
Next, the definition \eqref{lz} gives, for $a\leqslant s_1<s_2\leqslant b$,
\begin{align*}
	\widetilde{\rho}(\zeta(s_1))=s_1<s_2=\widetilde{\rho}(\zeta(s_2)),
\end{align*}
which implies $\zeta(s_1)>\zeta(s_2)$ by the monotonicity of $\widetilde{\rho}$ and thus shows that $\zeta$ is strictly decreasing on $[a,b]$. In particular, for $s\in[a,b]$,
\begin{align}
	\zeta(b)\leqslant\zeta(s)\leqslant\zeta(a).
	\label{lzr}
\end{align}
Hence, by using \eqref{zb} and \eqref{lzr}, we obtain from \eqref{lp2}, for $\rho\in [a,b]$ and $x_3\in[h_-,h_+]$,
\begin{align*}
	W(\rho,x_3)
	&\leqslant \bigl(|x_3|+\max\{|\zeta(b)|,|\zeta(a)|\}\bigr)
	\left|\int_{\bar{\rho}(x_3)}^\rho 1\,\mathrm ds\right|
	\lesssim |\varrho|,
\end{align*}
which, combined with the lower bound \eqref{l4}, proves \eqref{lpb}.

If $\bar{\rho}'<0$ on $[h_-,h_+]$, then by \eqref{lz} and \eqref{lsdfsz} we have
\begin{align*}
	|s-\bar{\rho}(x_3)|
	&=\bigl|\widetilde{\rho}(\zeta(s))-\widetilde{\rho}(x_3)\bigr|
	=\left|\int_{\zeta(s)}^{x_3}\widetilde{\rho}'(y)\,\mathrm dy\right|
	\geqslant c|x_3-\zeta(s)|,
\end{align*}
where $c:=\min\{1,\min_{[h_-,h_+]}(-\bar{\rho}')\}>0$. Inserting this bound into \eqref{lp2} yields
\begin{align*}
	cW(\rho,x_3) \leqslant \left|\int_{\bar{\rho}(x_3)}^\rho
	|s-\bar{\rho}(x_3)|\,\mathrm ds\right|
	={|\varrho|^2}/{2},
\end{align*}
which yields \eqref{lpsb}. This completes the proof.
\end{proof}
\begin{remark}
	If $\bar{\rho}'<0$ on $[h_-,h_+]$, then $\widetilde{\rho}$ is strictly decreasing on $\mathbb R$, so \eqref{lz} gives $\zeta(s)=\widetilde{\rho}^{-1}(s)$ for all $s\in[a,b]$. Thus, for any $\rho\in[a,b]$, \eqref{lp2} has the same form as  \eqref{wp2}, with $\widetilde{\rho}$ as the reference profile.
\end{remark}

Following the argument of Proposition \ref{ap} with a slight modification, we can establish the following uniform-in-time estimates.
\begin{proposition}\label{la}
Let $(\varrho,u,P)$ be the local solution mentioned before Lemma \ref{lp1} and assume that the initial data satisfy either \eqref{lsd} or \eqref{lfd}, 
then it holds that, for sufficiently small $\varepsilon  $,
	\begin{align}
		&\sup_{0\leqslant t\leqslant T}\{\|u(t)\|_2^2
		+\|(\varrho,u_t,\nabla P)(t)\|_0^2\}\notag+\int_0^T\|\nabla (u, u_t)\|_0^2 \dt
		\\
&\lesssim 
		\begin{cases}
			\|\varrho^0\|_0^2+\|u^0\|_2^2, & \text{if \eqref{lsd} holds};\\
			\|\varrho^0\|_{L^1}+\|u^0\|_2^2, & \text{if \eqref{lfd} holds}.
		\end{cases}
		\label{lfb1}
	\end{align}
\end{proposition}
\begin{proof}
Let $E$  resp.  $Y$ be defined by \eqref{e}  resp.  \eqref{y} with $\Omega=\Omega_h$  and  $W$ in place of $W_\eta$. Adding \eqref{lpi} to the kinetic energy identity \eqref{2612111242} with $\Omega=
\Omega_h$ and then integrating over $[0,t]$, we obtain
	\begin{align*}
		E(t)+\int_0^t\|\nabla u(\tau)\|_0^2\,\mathrm d\tau=E(0).
	\end{align*}
	Moreover, the lower bound for $W$ in \eqref{lpb} and $\rho\geqslant a$ imply
	\begin{align}
		\|\varrho(t)\|_0^2+\|u(t)\|_0^2\lesssim E(t).
		\label{lec}
	\end{align}

	Repeating the proof of Lemma~\ref{te} with the Sobolev inequalities on $\Omega_{h}$ and the  Poincar\'e inequality with the vertical spatial derivative
\begin{align}
 \|f\|_{0}\lesssim \|\partial_3 f\|_0 \mbox{ for any }f\in H^1_0 ,	\label{lec2}
	\end{align} we also obtain \eqref{u} with $\Omega_h$ in place of $\Omega$. Thanks to \eqref{lec} and  the classical regularity theorem of Stokes equations with no-slip boundary condition \cite[Theorem~2.1 on p.~248]{AS03b} for the slab domain,  we can argue as in the derivation of \eqref{c2} to obtain
	\begin{align}
		&\sup_{0\leqslant \tau\leqslant t}
		\{\|(\varrho,u_t,\nabla P)(\tau)\|_0^2+\|u(\tau)\|_2^2\}
		+\int_0^t\|\nabla( u, u_t)\|_0^2\mathrm{d}\tau\notag\\
		&\lesssim E(0)+Y(0)+\sup_{0\leqslant \tau\leqslant t}\|u(\tau)\|_2^4
		+\int_0^t\|u\|_2\|\nabla u_t\|_0^2\mathrm{d}\tau\notag\\
		&\quad +\int_0^t
		\bigl(\|u\|_2^4+\|\varrho\|_0^{4/3}\bigr)\|\nabla u\|_0^2\mathrm{d}\tau.
		\label{lc}
	\end{align}
We next estimate the initial term $E(0)+Y(0)$ in \eqref{lc}. 

Recalling \eqref{2612132244}, it is easy to see that
for $\varepsilon\leqslant1$ 
\begin{align*}
Y(0)\lesssim  \|\varrho^0\|_0^2+\|u^0\|_2^2+\|u^0\|_2^4 
\lesssim \|\varrho^0\|_0^2+\|u^0\|_2^2 .
\end{align*}
For the case \eqref{lsd}, the quadratic upper bound \eqref{lpsb} yields
\begin{align*}
E(0)+Y(0)
&\lesssim  \|\varrho^0\|_0^2+\|u^0\|_2^2 
+\int_{\Omega}W(\rho^0,x_3)\dd
\lesssim  \|\varrho^0\|_0^2+\|u^0\|_2^2 .
\end{align*}
For the case \eqref{lfd}, we instead use the upper bound in \eqref{lpb} and
	\begin{align*}
		\|\varrho^0\|_0^2
		\leqslant\|\varrho^0\|_{L^\infty}\|\varrho^0\|_{L^1}
		\lesssim \|\varrho^0\|_{L^1}
	\end{align*}
	to obtain
	\begin{align*}
		E(0)+Y(0)
		\lesssim  \|\varrho^0\|_0^2+\|u^0\|_2^2+\|\varrho^0\|_{L^1} 
		\lesssim  \|\varrho^0\|_{L^1}+\|u^0\|_2^2 .
	\end{align*}
Combining the two cases above, we arrive at
	\begin{align*}
		E(0)+Y(0)\lesssim 
		\begin{cases}
			\|\varrho^0\|_0^2+\|u^0\|_2^2, & \text{if \eqref{lsd} holds};\\
			\|\varrho^0\|_{L^1}+\|u^0\|_2^2, & \text{if \eqref{lfd} holds}.
		\end{cases}
	\end{align*}

	With the above bound, we apply a continuity argument similar to that in the proof of Proposition~\ref{ap} to \eqref{lc} and then obtain \eqref{lfb1} for sufficiently small $\varepsilon$. This completes the proof.
	\end{proof}

In addition, following the argument of Proposition \ref{apasdfa}, we also obtain the higher-order regularity estimates for the local solutions defined on $\Omega_{h}$. 
\begin{proposition}\label{apasdfsdfa} 
Let $(\varrho,u,P)$ be the local solution mentioned in Proposition \ref{la} with  sufficiently small $\varepsilon  $,
it holds that  
\begin{align}
 \sup_{0\leqslant t\leqslant T}\{\|\nabla \varrho(t)\|^2_{L^{\alpha}}\}+
\int_0^T\left(\|\nabla u\|_{L^\infty}^2+ \|u\|_{W^{2,6}}^2+\|\nabla P\|_{L^6}^2\right)\mathrm{d}t
\leqslant c(T)\bigl(\|\nabla \varrho^0\|_{L^\alpha}^2+1\bigr).\label{ftdsaf1} 
	\end{align}
\end{proposition}

Exploiting Propositions \ref{le} with $\Omega=\Omega_h$, \ref{la} and \ref{apasdfsdfa},
we extend the local solution $(\varrho,u)$ to a global solution. Moreover, the global solution $(\varrho,u)$ satisfies the boundedness \eqref{2612081s8} and the regularity \eqref{tc} with $\Omega=\Omega_h$, and the solution is uniquely defined due to the uniqueness of local solutions in Proposition  \ref{le}. Since the estimate \eqref{lfb1} is uniform with respect to $T$, the global solution $(\varrho,u)$ also satisfies \eqref{lg}.
	
To complete the proof of Theorem \ref{l1}, we shall prove \eqref{ld}. 
Following the arguments of \eqref{vd}, \eqref{ad}, \eqref{26121022}, \eqref{lwd} and  \eqref{26121200} with the help of the estimates in \eqref{lg} and \eqref{lec2}, we also have 
\begin{align}
&\|u(t)\|_1+\|u_t(t)\|_0\to0,\label{lvl}\\
&\|\mathbb P\bigl(\varrho(t)\e-\Delta u(t)\bigr)\|_0\to0,
\nonumber\\
&	\Delta u(t)\rightharpoonup0 \text{ in }L^2 ,\mbox{ as }t\to\infty,
		\nonumber
	\end{align}
and for any given sequence  $\{t_n\}_{n=1}^{+\infty}$ satisfying $t_n\to +\infty$ as $n\to \infty$, there exists a subsequence, still denoted by $t_n$, such that
	\begin{align*}
		\varrho(t_n)\rightharpoonup\varrho_\infty \text{ in }L^2,
	\end{align*}
where 
\begin{align*}
 (\partial_2\varrho_\infty,-\partial_1\varrho_\infty,0)=0 \mbox{ in }H^{-1}.
\end{align*} 
Thus $\varrho_\infty$ depends only on $x_3$. Since $\varrho_\infty\in L^2 $ and the domain is a slab, we further obtain $\varrho_\infty=0$.
	As the sequence $t_n\to\infty$ was arbitrary, it follows that 
$$\varrho(t)\rightharpoonup0\mbox{ in }L^2\mbox{ as }t\to\infty,$$ which, together with \eqref{lvl}, yields \eqref{ld}. This completes the proof of Theorem \ref{l1}.

\section{Proof of Theorem \ref{dg1}}\label{dg2}
This section is devoted to the proof of Theorem \ref{dg1}. To begin with, we shall first establish the preservation of the boundary trace of $\varrho$.
\begin{lemma}\label{dt}
Let $(\varrho,u) $ be the solution given in Theorems~\ref{t} or \ref{l1}. Then, we have 
$$\varrho(t)=\varrho^0\mbox{ on }\partial \Omega\mbox{ for any }t\geqslant0.$$
\end{lemma}
\begin{proof}
	Let $T>0$. For any given $t\in[0,T]$, integrating \eqref{s}$_1$ over $[0,t]$ gives
	\begin{align}
		\varrho^0-\varrho(t)
		=\int_0^t u\cdot\nabla\varrho\,\mathrm d\tau
		+\int_0^t\bar{\rho}'u_3\,\mathrm d\tau.
		\label{dti}
	\end{align}
	By the interpolation inequality, the Sobolev embedding $W^{2,6}\hookrightarrow W^{1,\infty}$ and \eqref{tc}, we obtain
	\begin{align*}
		\int_0^T\|u\|_{W^{1,\alpha}}\dt
		&\lesssim\int_0^T\|u\|_1^{2/\alpha}
		\|u\|_{W^{1,\infty}}^{1-2/\alpha}\dt\\
		&\lesssim\int_0^T\bigl(\|u\|_1+\|u\|_{W^{2,6}}\bigr)\dt\\
		&\lesssim T\sup_{0\leqslant t\leqslant T}\|u(t)\|_1
		+T^{1/2}\left(\int_0^T\|u\|_{W^{2,6}}^2\dt\right)^{1/2}
		<\infty,
	\end{align*}
	which, together with $\bar{\rho}(x_3)\in C^2(\overline{\Omega})$ and the no-slip boundary condition in \eqref{ibc}, implies that the last integral in \eqref{dti} belongs to $W_0^{1,\alpha}$. In addition, $\varrho^0-\varrho(t)\in W^{1,\alpha}$, thus
	\begin{align}
		F(t):=\int_0^t u\cdot\nabla\varrho\,\mathrm d\tau
		\in W^{1,\alpha}.
		\label{dtfh1}
	\end{align}
	
	For each $x\in\Omega$, we choose $y\in\partial\Omega$ satisfying $|x-y|=d(x):=\operatorname{dist}(x,\partial\Omega)$, and then use the no-slip boundary condition of $u$ to obtain
	\begin{align*}
		|u(x,\tau)|
		&=|u(x,\tau)-u(y,\tau)|\\
		&=\left|\int_0^1
		\frac{\mathrm d}{\mathrm d\theta}
		u\bigl(y+\theta(x-y),\tau\bigr)\,\mathrm d\theta\right|\\
		&=\left|\int_0^1
		(x-y)\cdot\nabla u\bigl(y+\theta(x-y),\tau\bigr)
		\,\mathrm d\theta\right|
		\leqslant d(x)\|\nabla u(\tau)\|_{L^\infty}.
	\end{align*}
	Noting that $(\varrho,u)$ satisfies \eqref{ftdsaf} in the bounded domain and \eqref{ftdsaf1} in the slab, we further deduce that
	\begin{align}
		\left\|\frac{F(t)}d\right\|_{L^\alpha}
		&\leqslant\int_0^t
		\left\|\frac{u(\tau)}d\right\|_{L^\infty}
		\|\nabla\varrho(\tau)\|_{L^\alpha}\,\mathrm d\tau\notag\\
		&\leqslant\|\nabla\varrho\|_{L^\infty(0,T;L^\alpha)}
		\int_0^T\|\nabla u(t)\|_{L^\infty}\dt<\infty.
		\label{dtfw}
	\end{align}
	By \eqref{dtfh1}, \eqref{dtfw} and \cite[Chapter~5, Theorem~3.4, p.~225]{EE18}, we obtain $F(t)\in W_0^{1,\alpha}$. Taking boundary traces in \eqref{dti} therefore yields
	\begin{align*}
		\varrho(t)|_{\partial\Omega}=\varrho^0|_{\partial\Omega}
		\quad\text{for all }t\in[0,T].
	\end{align*}
	Thus the proof is complete.
\end{proof}
 
Now we first prove  the first conclusion in Theorem~\ref{dg1} by contradiction. If \eqref{bgg} fails, there exists a sequence $\{t_n\}_{n=1}^{+\infty}$ such that $t_n\to +\infty$ as $n\to \infty$ and
	\begin{align}
		\sup_{n\geqslant 1}\{\|\partial_i\varrho(t_n)\|_{L^\alpha}\}<\infty,
		\label{bdb}
	\end{align}
where $i\in\{1,2\}$ and $\alpha>3$.
In view of \eqref{hs} and \eqref{hm}, there exists a subsequence (still labelled by $\partial_i\varrho(t_n)$) such that, for any $\phi\in C_0^\infty(\Omega)$, 
\begin{align*}
\lim_{n\to\infty}\int_\Omega\partial_i\varrho(t_n)\phi\dd
=-\lim_{n\to\infty}\int_\Omega\varrho(t_n)\partial_i\phi\dd
=-\int_\Omega\varrho_\infty\partial_i\phi\dd=0,
\end{align*}
where we have used the integration by parts in the first identity. 
Exploiting \eqref{bdb}, the above convergence and the density of $C_0^\infty(\Omega)$ in $L^{\alpha'}$, where $\alpha'$
satisfies
$$\frac{1}{\alpha}+\frac{1}{\alpha'}=1,$$
 we obtain
	\begin{align}
		\partial_i\varrho(t_n)\rightharpoonup0
	 \text{ in }L^\alpha.
		\label{bdw}
	\end{align}
Noting that $1\in L^{\alpha'}$ and making use of Lemma~\ref{dt}, \eqref{bdw}  and integration by parts, we arrive at
	\begin{align*}
		0\ne\int_{\partial\Omega}\varrho^0n_i\,\mathrm dS
		=\int_{\partial\Omega}\varrho(t_n)n_i\,\mathrm dS
		=\int_\Omega\partial_i\varrho(t_n)\dd\to0.
	\end{align*}
	This contradiction proves the validity of \eqref{bgg}. 
	
Finally we also prove the second conclusion in Theorem~\ref{dg1} by contradiction. Suppose that \eqref{lgg} fails, so we can choose a sequence $\{t_n\}_{n=1}^{+\infty}$ such that $t_n\to +\infty$ as $n\to \infty$ and$$\sup_{n\geqslant 1}\{\|\partial_3\varrho(t_n)\|_{L^\alpha}\}<\infty.$$
Arguing as in the derivation of \eqref{bdw} with the help of the convergence of $\varrho(t)$ in \eqref{ld}, we obtain
\begin{align}
	\partial_3 \varrho(t_n)\rightharpoonup0
	 \text{ in }L^\alpha(\Omega).
	\label{ldvw}
\end{align}
Let $\psi(x_3)\in C^1[h_-,h_+]$ satisfy $\psi(h_-)=1$ and $\psi(h_+)=0$. Thus for any given $\phi(x_1,x_2)\in C_0^0(\mathbb{R}^2)$, we have
\begin{align*}
\int_{\mathbb{R}^2} \varrho^0|_{{x_3=h_-}} \phi \mathrm{d}x_1\mathrm{d}x_2=&\int_{\mathbb{R}^2} \varrho(t_n) |_{{x_3=h_-}} \phi \mathrm{d}x_1\mathrm{d}x_2
=-\int_{\Omega_h}\partial_3(\varrho(t_n)\psi(x_3)) \phi \mathrm{d}x \nonumber \\
=&-\int_{\Omega_h}(\partial_3\varrho(t_n)\psi(x_3)+\varrho(t_n) \psi'(x_3)) \phi \mathrm{d}x. 
\end{align*}
Taking the limit with respect to $t_n\to \infty$ in the above identity, and then using \eqref{ld} and \eqref{ldvw}, we obtain
\begin{align*}
\int_{\mathbb{R}^2} \varrho^0|_{{x_3=h_-}} \phi \mathrm{d}x_1\mathrm{d}x_2=0,
\end{align*}
which yields
$$\varrho^0|_{{x_3=h_-}}=0.$$
Similarly, we also have $\varrho^0|_{{x_3=h_+}}=0$, which, together with the above result, implies 
 $$\varrho^0|_{\partial\Omega}=0.$$
 This obviously contradicts the initial condition $\varrho^0|_{\partial\Omega}\not\equiv0$. Therefore \eqref{lgg} holds. The proof is complete.

\vspace{4mm} 
\begingroup\emergencystretch=2em\relax\noindent\textbf{Acknowledgements.}
Fei Jiang was partially supported by NSFC (Grant Nos. 12525109,
12371233 and 12231016), the Natural Science Foundation of Fujian
Province of China (Grant No. 2024J011011).
\endgroup
\renewcommand\refname{References}
\renewenvironment{thebibliography}[1]{\section*{\refname}
\list{{\arabic{enumi}}}{\def\makelabel##1{\hss{##1}}\topsep=0mm
\parsep=0mm
\partopsep=0mm\itemsep=0mm
\labelsep=1ex\itemindent=0mm
\settowidth\labelwidth{\small[#1]}\leftmargin\labelwidth \advance\leftmargin\labelsep
\advance\leftmargin -\itemindent
\usecounter{enumi}}\small
\def\newblock{\ }
\sloppy\clubpenalty4000\widowpenalty4000
\sfcode`\.=1000\relax}{\endlist}
\bibliographystyle{model1b-num-names}

\end{document}